\documentclass[11pt,reqno]{amsart}
\usepackage[colorlinks, linkcolor=magenta, citecolor=magenta, urlcolor=red!80!gray, pagebackref]{hyperref}
\usepackage{amssymb}
\usepackage{amsmath,pifont}
\allowdisplaybreaks[4]
\usepackage{mathtools}
\usepackage[all]{xy}
\usepackage{mdwtab}
\usepackage{subcaption}
\usepackage{stmaryrd}
\usepackage{tikz}
\usepackage{mathrsfs}

\usetikzlibrary{arrows.meta}
\usetikzlibrary{positioning,fit,calc}
\usepackage[indent]{parskip}
\usepackage{url}
\usepackage{enumitem}
\usepackage{fullpage}
\usepackage[mark=o,edge length=1.5cm,root-radius=0.18cm]{dynkin-diagrams}
\usepackage{bm}
\usepackage{threeparttable}
\usepackage{pifont}
\usepackage{amssymb}
\usepackage{makecell}

\usepackage{caption}

\usepackage{graphicx}
\usepackage{booktabs}
\usepackage{comment, amsgen, amscd, xspace, epsfig, float, epic}

\usepackage[left=1.2in, right=1.2in, top=1in, bottom=1in]{geometry}

\usepackage{multirow}
\usepackage{tikz}
\usepackage{threeparttable}
\usepackage{enumitem}
\usepackage{fancyhdr}

\usepackage{etoolbox}
\patchcmd{\section}{\scshape}{\bfseries}{}{}
\patchcmd{\subsubsection}{\itshape}{\bfseries}{}{}
\makeatletter
\renewcommand{\@secnumfont}{\bfseries}
\makeatother
\xyoption{all}
\theoremstyle{plain}

\newtheorem{Thm}[equation]{Theorem}
\newtheorem{Lem}[equation]{Lemma}
\newtheorem{Cor}[equation]{Corollary}
\newtheorem{Rem}[equation]{Remark}
\newtheorem{Prop}[equation]{Proposition}
\newtheorem{Exam}[equation]{Example}
\newtheorem{Def}[equation]{Definition}

\numberwithin{equation}{section}

\DeclareMathAlphabet\mathsf{OT1}{cmss}{m}{n}

\newcommand{\fra}{{\mathfrak a}}       
\newcommand{\frb}{{\mathfrak b}}

\newcommand{\frh}{{\mathfrak h}}

\newcommand{\frl}{{\mathfrak l}}
\newcommand{\frn}{{\mathfrak n}}

\newcommand{\frp}{{\mathfrak p}}

\newcommand{\fru}{{\mathfrak u}}

\newcommand{\frg}{\mathfrak{g}}

\newcommand{\C}{\mathbb C}      
\newcommand{\Z}{\mathbb Z}      

\newcommand{\GKD}{\operatorname{GKdim}}

\usepackage{enumitem}
\setlist[enumerate,1]{font=\textup,
	leftmargin=5mm,labelsep=0.2em,topsep=1mm,itemsep=1mm,itemindent=1em,listparindent=1em}
\setlist[enumerate,2]{font=\textup, leftmargin=3mm,labelsep=0.2mm,topsep=1mm,itemsep=1mm,itemindent=1em}
\setlist[enumerate,3]{font=\textup, leftmargin=4mm,labelsep=1mm,topsep=1mm,itemsep=1mm,itemindent=1em,listparindent=1em}
\setlist[enumerate,4]{font=\textup, leftmargin=5mm,labelsep=1mm,topsep=1mm,itemsep=1mm,itemindent=1em,listparindent=1em}

\begin{document}
	
\title[Reducibility of PVM]{Reducibility of parabolic Verma modules for basic classical Lie superalgebras}


\author{Jing Jiang}
\address{
	School of Mathematical Sciences, East China Normal University, Shanghai 200241, China} 
\email{jjsd6514@163.com}

\begin{abstract}
We study parabolic Verma modules induced from finite-dimensional modules over purely even Levi subalgebras of basic classical Lie superalgebras. We establish that such a module is irreducible precisely when its simple quotient shares the same GK dimension and Bernstein degree. Furthermore, by computing a nonnegative integer $\Theta_i(\lambda)$ via the Weyl dimension formula, we prove that $\Theta_i(\lambda) = 0$ if and only if $\mathcal{J}^i_\lambda = 0$. Using the determinant formula of Oshima--Yamazaki together with the Weyl dimension formula, we obtain an irreducibility criterion, bounds on the top Bernstein degree of the simple quotient, and divisibility properties of the constant $\Theta_i(\lambda)$. As an application of this result, we provide an irreducibility criterion for parabolic Verma modules over Lie algebras.
\end{abstract}



\maketitle

\tableofcontents

\section{Introduction}\label{section-intro}
The representation theory of Lie algebras and their universal enveloping algebras is crucial in the study of Verma modules.  Naturally, one seeks to determine precisely when a Verma module is irreducible or reducible, and in the reducible case, to identify its composition factors.

A fundamental tool is Jantzen’s criterion \cite{Jan77}. But in general, this criterion is very complicated in application. One useful approach to reducibility is to consider the GK dimension. For a scalar parabolic Verma module $M$ associated with a finite-dimensional semisimple Lie algebra, Bai--Xiao \cite{BX19}  proved that $M$ is irreducible if and only if the GK dimension of its simple quotient $L$ is exactly $\dim\fru$. By this irreducibility criterion, the authors of \cite{BJ24,HKZ19} (resp. \cite{Jia25,JW26})  determined the highest weights for which 
scalar generalized Verma modules associated to maximal (resp. minimal) parabolic subalgebras are reducible. Kubo \cite{Ku12} established practical reducibility criteria to address the reducibility problem for scalar generalized Verma modules related to exceptional simple Lie algebras and certain maximal parabolic subalgebras. Building on Kubo’s work, He \cite{He16} determined the reducibility for all scalar generalized Verma modules of Hermitian symmetric pairs. Subsequently, He--Kubo--Zierau \cite{HKZ19} resolved the reducibility for all scalar generalized Verma modules attached to maximal parabolic subalgebras. Finally, Bai--Xiao \cite{BX21} extended this by characterizing the reducibility for all (non-scalar) generalized Verma modules of Hermitian symmetric pairs. 

Gelfand and Kirillov introduced the growth invariant that bears their names in their 1966 study of quotient division rings of universal enveloping algebras \cite{GK66}. For a finitely generated module over the enveloping algebra of a finite-dimensional Lie algebra, the GK dimension is the degree of the 
Hilbert polynomial associated with a good PBW filtration \cite[Chapter 7]{KL00}.  More generally,
GK dimension equals the dimension of the support of the associated graded module, which is the dimension of the associated variety. Vogan used it to study Harish-Chandra modules \cite{Vo78}. Joseph investigated
its relation to annihilators and associated varieties of simple highest weight modules \cite{Jo78,Jo84}. Bai--Xiao--Xie developed algorithms for computing the GK dimensions of simple highest weight
modules in the classical types using Lusztig's $\mathbf a$-function \cite{BXX23}.

For non-scalar parabolic Verma modules, the irreducibility criterion in \cite{BX19} is no longer applicable, let alone for Lie superalgebras. The goal of this paper is to fill in this gap. For a basic classical Lie superalgebra $\frg$, denote by $M_{\mathfrak{p}}(\lambda)$ the parabolic Verma module with parabolic subalgebra $\frp=\frl\oplus\fru$ as in Section \ref{section-pre}. Let $L(\lambda)$ be the simple quotient of $M_{\mathfrak{p}}(\lambda)$ and $\mathfrak u^-$ the opposite nilradical. For a module $X$ of GK dimension at most $d$, write ${\sf e}_d(X)$ for the coefficient of $\binom{n}{d}$ in its Hilbert polynomial in the binomial
basis. It equals the Bernstein degree ${\sf e}(X)$ if $\operatorname{GKdim}X=d$ and is zero in smaller GK dimension. The first main result is the following. 

\begin{Thm}[Lie superalgebra]\label{main-Thm}
    Let $M_{\mathfrak{p}}(\lambda)$ be a parabolic Verma module. Denote $d=\GKD M_\frp(\lambda)=\dim\fru_0^-$. Then the following are equivalent.
\begin{enumerate}
    \item $M_{\mathfrak{p}}(\lambda)$ is irreducible.

    \item ${\sf e}_d(L(\lambda))={\sf e}_d(M_{\mathfrak{p}}(\lambda))$.

    \item $(\GKD L(\lambda),{\sf e}(L(\lambda)))=(\dim\fru_0^-,2^{\dim\fru_1^-}\dim_{\C}V(\lambda))$.
\end{enumerate}
\end{Thm}


As an application, we have the following second main result.

\begin{Thm}[{(Lie algebra)  Theorem \ref{main-Thm-Lie-algebra}}]\label{main-thm-second}
    Let $M_{\mathfrak{p}}(\lambda)$ be a parabolic Verma module. Then the following are equivalent.
\begin{enumerate}
    \item $M_{\mathfrak{p}}(\lambda)$ is irreducible.

    \item $(\GKD L(\lambda),{\sf e}(L(\lambda)))=(\dim\fru,\dim_{\C}V(\lambda))$.
\end{enumerate}
\end{Thm}

To avoid excessive notation, the notation used in Sections \ref{section-intro}--\ref{section-divisibility} is defined in the Lie superalgebra setting. In Section \ref{section-application}, the same notation is adopted and is interpreted at the Lie algebra level. Theorem \ref{main-thm-second} can be regarded as a corollary of Theorem \ref{main-Thm} since $\dim(\fru_1^-)=0$ in the Lie algebra setting. Moreover, we provide a new proof of Theorem \ref{main-thm-second} using socular simple submodules in Section \ref{section-application}.

Unlike the character identities in \cite[Theorems 2 and 3]{OY18}, our criterion in Theorem \ref{theta-reducibility} involves only integers computed from the  Weyl dimension formula. The interpretation in terms of Jantzen filtrations further gives bounds for the top Bernstein degree of $L(\lambda)$. In Section \ref{section-divisibility}, we establish divisibility properties of these integers. Then we have the following theorem.
\begin{Thm}[{(Lie superalgebra) Theorem \ref{theta-reducibility}}]
    For every $i$, $\Theta_i(\lambda)\in \Z_{\geq0}$ and 
    $$\Theta_i(\lambda)=0\Longleftrightarrow\mathcal J_\lambda^i=0.$$
    In particular, $M_\frp(\lambda)$ is irreducible if and only if $\Theta(\lambda)=0$.
\end{Thm}
As a corollary of the above theorem, we have the following result.

\begin{Cor}[{(Lie superalgebra) Corollary \ref{cor-irreducibility}}]
Let $\lambda\in P^+(\Delta_{\mathfrak{l}})$. Then the following conditions are equivalent.
\begin{enumerate}
\item $M_{\mathfrak{p}}(\lambda)$ is irreducible.

\item $\Theta_i(\lambda)<G_i$ for every $1\leq i\leq n$.

\item $\Theta(\lambda)<G$.

\item $\Psi_{\lambda,\mathrm{iso}}=\varnothing$ and $\Theta(\lambda)<2^{\dim\fru_1^-}$.

\item $\Psi_{\lambda,\mathrm{iso}}=\varnothing$ and
        \[
            \sum_{\alpha\in
            \Psi_{\lambda,\mathrm{non\text{-}iso}}}
            \prod_{\substack{
                \gamma\in\Delta_{\mathfrak{l}}^+\\
                (\alpha,\gamma^\vee)\neq0
            }}
            \left(
                1-\frac{n_\alpha(\alpha,\gamma^\vee)}
                {(\lambda+\rho,\gamma^\vee)}
            \right)=0.
        \]
    \end{enumerate}
\end{Cor}

This paper is organized as follows. In Section \ref{section-pre} we give some necessary preliminaries. In Section \ref{section-proof}, we give the proof of Theorem \ref{main-Thm}. In Section \ref{section-conn}, we define two constants $\Theta(\lambda)$ and $\Theta_i(\lambda)$, and then give the relation between the  irreducibility of $M_\frp(\lambda)$ and $\Theta(\lambda)$. Section \ref{section-divisibility} computes the optimal common divisors using finite differences.  In Section \ref{section-application}, we give a new proof of the irreducibility criterion of $M_\frp(\lambda)$, although this follows immediately as a corollary of Theorem \ref{main-Thm}.

\section{Preliminaries}\label{section-pre}
In this section,  we give full preliminaries on parabolic subalgebra, parabolic Verma module and GK dimension. See \cite{OY18} for more details.

Assume that $\frg$ is one of the following basic classical Lie superalgebras: 
\begin{align}\label{classical-type}
    &A(m-1,n-1)\text{ with }m\neq n,\quad B(m,n),\quad C(n+1),
       \quad D(m,n),\notag\\
    &G(3),\quad F(4),\quad D(2,1;\alpha)\text{ with }\alpha\neq0,-1.
\end{align}

Let $\Delta$ be a root system for a basic classical Lie superalgebra $\frg$ with a given Cartan subalgebra $\frh$. Given a positive system $\Delta^+$, denote the simple system by $\Pi$. Similarly we denote by $\Delta^-$ the corresponding set of negative roots.  Set $\Delta^+_i=\Delta^+\cap \Delta_i$ and $\Delta^-_i=\Delta^-\cap \Delta_i$ for $i\in \mathbb{Z}_2=\{0,1\}$. Then we have $$\Delta^+=\Delta^+_0\cup\Delta^+_1.$$

Let us define the set $\overline{\Delta}_{0}$ and the set of \textit{isotropic} roots $\overline{\Delta}_{1}$ by
\[
\overline{\Delta}_{0} := \{\alpha \in \Delta_{0} \mid \alpha/2 \notin \Delta_{1}\} \subset \Delta_{0} , \quad \overline{\Delta}_{1} := \{\alpha \in \Delta_{1} \mid 2\alpha \notin \Delta_{0}\} \subset \Delta_{1} .
\]
Also, write
\[
\overline{\Delta}_{0}^+ = \overline{\Delta}_{0} \cap \Delta^+ , \quad \overline{\Delta}_{1}^+ = \overline{\Delta}_{1} \cap \Delta^+ .
\]
It is known that an odd root $\alpha$ is isotropic (i.e. $\alpha \in \overline{\Delta}_{1}$) if and only if $(\alpha, \alpha) = 0$. The set of non-isotropic roots is then defined to be the complement of $\overline{\Delta}_{1}$:
\[
\Delta_{\text{non-iso}} := \Delta_{0} \cup (\Delta_{1} \setminus \overline{\Delta}_{1}) .
\]

For a non-isotropic root $\alpha \in \Delta$, let us denote its Weyl reflection by $s_\alpha$ and define its coroot $\alpha^\vee \in \mathfrak{h}$ by
\[
( \lambda, \alpha^\vee ) = \frac{2(\lambda, \alpha)}{(\alpha, \alpha)}
\]
for all $\lambda \in \mathfrak{h}^*$. Here $(-, -):\frh^*\times\frh\to\C$ is the canonical pairing.

 Define $$\frn^+=\bigoplus_{\alpha\in\Delta^+}\frg^{\alpha},\qquad\frn^-=\bigoplus_{\alpha\in\Delta^-}\frg^{\alpha}$$
 for root space $\frg^{\alpha}=\{g\in\frg | [h,g]=\alpha(h)g, \forall h\in\frh\}$. Then we obtain a triangular decomposition $$\frg=\frn^-\oplus\frh\oplus\frn^+$$ of $\frg$ and denote by $\frb=\frh\oplus\frn^+$ the {\it standard Borel subalgebra} of $\frg$ (corresponding to $\Delta^+$). Set $\frb=\frb_0\oplus\frb_1$, where $\frb_i=\frb\cap\frg_i$ for $i\in\mathbb{Z}_2$. 

Given the positive system $\Delta^+$, put
$$\rho=\frac{1}{2}\bigg(\sum_{\alpha\in\Delta_0^+}\alpha-\sum_{\beta\in\Delta_1^+}\beta\bigg),\qquad w\cdot \nu=w(\nu+\rho)-\rho.$$
\subsection{Parabolic subalgebra and parabolic Verma module}
Choose a subset ${\rm I}\subset\Pi\cap\Delta_0$. Define
$$\Delta_{\mathfrak{l}} := \mathbb{Z}{\rm I} \cap \Delta,\qquad
\Delta_{\mathfrak{u}} := \Delta^{+} \setminus \Delta_{\mathfrak{l}},\qquad \Delta_{\fru,0}:=\Delta_\fru\cap\Delta_0,\qquad \overline{\Delta}_{\fru,0}:=\Delta_\fru\cap\overline{\Delta}_0.$$
Let us define the subalgebras $\frp$, $\frl$, $\fru$ by
\begin{align*}
\mathfrak{l} &:= \mathfrak{h} \oplus \bigoplus_{\alpha \in \Delta_{\mathfrak{l}}} \mathfrak{g}^{\alpha}, \\
\mathfrak{u} &:= \bigoplus_{\alpha \in \Delta_{\mathfrak{u}}} \mathfrak{g}^{\alpha}, \\
\mathfrak{u}^- &:= \bigoplus_{\alpha \in \Delta_{\mathfrak{u}}} \mathfrak{g}^{-\alpha}, \\
\mathfrak{p} &:= \mathfrak{h} \oplus \bigoplus_{\alpha \in \Delta_{\mathfrak{l}} \cup \Delta^{+}} \mathfrak{g}^{\alpha} = \mathfrak{l} \oplus \mathfrak{u},
\end{align*}
where $\frg^{\alpha}=\{g\in\frg | [h,g]=\alpha(h)g, \forall h\in\frh\}$ is the root space. It then follows that $\mathfrak{l} \subset \mathfrak{g}_{0}$, and the subalgebra $\mathfrak{l}$ is a reductive Lie algebra with root system $\Delta_{\mathfrak{l}}$. Write $\Delta_{\mathfrak{l}}^+=\Delta_{\mathfrak{l}}\cap\Delta^+$. Let us denote the Weyl group of $\mathfrak{l}$ by $W_{\mathfrak{l}}$ and $\rho_\frl=\frac{1}{2}\sum_{\gamma\in\Delta_\frl^+}\gamma$. The subalgebra $\mathfrak{p}(\supset \mathfrak{b})$ is a {\it parabolic subalgebra} of $\mathfrak{g}$, and we consider parabolic Verma modules with respect to this subalgebra. Note that when ${\rm I} = \varnothing$ then $\mathfrak{p}$ coincides with the Borel subalgebra $\mathfrak{b}$.

The group $W_{\mathfrak{l}}$ preserves parity and permutes the positive roots outside $\Delta_{\mathfrak{l}}^+$. Indeed, a simple reflection in $\mathrm{I}$ leaves the coefficients of the simple roots outside $\mathrm{I}$ unchanged. Thus $\rho - \rho_{\mathfrak{l}}$ is $W_{\mathfrak{l}}$-invariant, so $(\rho, \gamma^\vee) = (\rho_{\mathfrak{l}}, \gamma^\vee)$ for every $\gamma \in \Delta_{\mathfrak{l}}$. Also, $(\beta, \gamma^\vee) \in \mathbb{Z}$ for all $\beta \in \Delta$ and $\gamma \in \mathrm{I}$, by the even root $\mathfrak{sl}_2$-action on $\mathfrak{g}$.

Let $V(\lambda)$ be a finite-dimensional irreducible $\frl$-module with highest weight $\lambda$. We can regard this as a $\mathfrak{p}$-module by letting $\mathfrak{u}$ act trivially on $V(\lambda)$. Then the {\it parabolic Verma module} $M_{\mathfrak{p}}(\lambda)$ is defined by
\[
M_{\mathfrak{p}}(\lambda) := \operatorname{Ind}_{\mathfrak{p}}^{\mathfrak{g}}(V(\lambda)) = \mathcal{U}(\mathfrak{g}) \otimes_{\mathcal{U}(\mathfrak{p})} V(\lambda).
\]
In the case ${\rm I} = \varnothing$, we denote the parabolic Verma module $M_{\mathfrak{p}}(\lambda)$ by $M(\lambda)$, and $M(\lambda)$ is called a {\it Verma module}. The irreducible quotient of $M(\lambda)$ is denoted by $L(\lambda)$. It is also the irreducible quotient of $M_{\mathfrak{p}}(\lambda)$. Denote by $N(\lambda)$ the unique maximal proper submodule of $M_{\mathfrak{p}}(\lambda)$.

\subsection{GK dimension}
\begin{Def}
  Let $A$ be an algebra generated by a finite-dimensional subspace $K$. Let $\{K_n\}$ be the linear span of all products of length at most $n$ in $K$. Then $\GKD A$ is defined by: $$\GKD A=\varlimsup\limits_{n\rightarrow \infty}\frac{\log\dim(K_n)}{\log n}.$$
\end{Def}
Moreover, the definition of the GK dimension can be extended to a left $A$-module, so we have the following definition.

\begin{Def}
   Let $A$ be an algebra generated by a finite-dimensional subspace $K$, and $M$ be a nonzero left $A$-module generated by a finite-dimensional subspace $M_0$. Then $\GKD M$ is defined by: $$\GKD M=\varlimsup\limits_{n\rightarrow \infty}\frac{\log\dim(K_nM_0)}{\log n}.$$  
\end{Def}

It is well known that the above two definitions are independent of the choice of $K$ and $M_0$. 

Let $N=\bigoplus_{m\geq 0}N_m$ be a nonzero finitely generated graded $S(\frg_0)$-module with $N(n)=\bigoplus_{m=0}^nN_m$. For $n\gg 0$, we have
\begin{align}\label{hilbert-poly}
  \dim N(n)=a_d\binom{n}{d}+a_{d-1}\binom{n}{d-1}+\cdots+a_0
\end{align}
for suitable constants $a_0,a_1,\cdots,a_d$ with $a_d>0$. Then we set ${\sf d}(N)=d$ and ${\sf e}(N)=a_d$. Equip $\mathcal{U}(\frg)$ with a standard filtration and denote the associated graded ring by $\text{gr }\mathcal{U}(\frg)$. Let $M$ be a nonzero finitely generated $\mathcal{U}(\frg)$-module and equip $M$ with a good filtration $\{M_n\}_{n\geq 0}$. Since $N=\text{gr }M$ is finitely generated over $\text{gr }\mathcal{U}(\frg)$ and thus over $S(\frg_0)$, then we set ${\sf d}(M) = {\sf d}(N)$ and ${\sf e}(M) = {\sf e}(N)$. It is not hard to show that ${\sf d}(M)$ and ${\sf e}(M)$ are independent of the good filtration. ${\sf d}(M)$ is the {\it GK dimension} of $M$ calculated either as a $\mathcal{U}(\frg)$-module or as a $\mathcal{U}(\frg_0)$-module and ${\sf e}(M)$ is the {\it Bernstein degree} of $M$. If $M$ is finite-dimensional, we have ${\sf d}(M)=0$ and ${\sf e}(M)=\dim M$. See \cite[Chapter 7]{KL00} for more details. The function in \eqref{hilbert-poly} is called the {\it Hilbert polynomial}. 

Set ${\sf d}(0)=-\infty$. For a fixed integer $d\geq0$ and a module $X$ with ${\sf d}(X)\le d$, define
\begin{equation}\label{eq:rel-degree}
 {\sf e}_d(X)=
 \begin{cases}
   {\sf e}(X),&\text{if }{\sf d}(X)=d,\\
   0,&\text{if }{\sf d}(X)<d .
 \end{cases}
\end{equation}
This is the coefficient at $\binom nd$ in \eqref{hilbert-poly}.

\begin{Lem}[{\cite[Lemma 7.3.12]{Mu12}}]
    Let $\fra$ be a subalgebra of the Lie superalgebra $\frg$ and let $N$ be a nonzero finitely generated $\mathcal{U}(\fra)$-module. Suppose $M=\operatorname{Ind}_{\mathfrak{a}}^{\mathfrak{g}}N$, and set $t_i=\dim \frg_i-\dim\fra_i$ for $i=0,1$. Then 
    $${\sf d}(M)={\sf d}(N)+t_0,\qquad {\sf e}(M)=2^{t_1}{\sf e}(N).$$
\end{Lem}

\begin{Lem}[{\cite[Lemma 2.4]{Vo78}}]\label{exact-sequence}
    Suppose that $M\neq0$ and $0 \to K \to M \to L \to 0$ is an exact sequence of finitely generated $\mathcal{U}(\mathfrak{g})$-modules $K, M, L$. Then $${\sf d}(M)=\max\{{\sf d}(K),{\sf d}(L)\}=d,\qquad{\sf e}(M)={\sf e}_d(M)={\sf e}_d(K)+{\sf e}_d(L).$$
\end{Lem}

\section{Proof of the main theorem}\label{section-proof}
In this section, we will prove Theorem \ref{main-Thm}.

\begin{Prop}\label{GK-e-M}
    We have $$\GKD M_{\mathfrak{p}}(\lambda)=\dim\fru_0^-,\qquad{\sf e}(M_{\mathfrak{p}}(\lambda))=2^{\dim\fru_1^-} \dim V(\lambda).$$ 
\end{Prop}
\begin{proof}
    Let $x_1, \ldots, x_d$ and $y_1, \ldots, y_q$ be bases, so that
\begin{align*}
    \mathfrak{u}_{0}^{-} &= \operatorname{span}_{\mathbb{C}}\{x_1, \dots, x_d\},\\
\mathfrak{u}_{1}^{-} &= \operatorname{span}_{\mathbb{C}}\{y_1, \dots, y_q\},
\end{align*}
and let $\{v_1,\dots,v_r\}$ be a basis of $V(\lambda)$. Then we have
\begin{align*}
    M_{\mathfrak{p}}(\lambda)&=\mathcal{U}(\mathfrak{g}) \otimes_{\mathcal{U}(\mathfrak{p})} V(\lambda)\\&=\big(\mathcal{U}(\fru^-)\otimes \mathcal{U}(\mathfrak{p})\big)\otimes_{\mathcal{U}(\mathfrak{p})} V(\lambda)\\&=\mathcal{U}(\fru^-)\otimes_{\C} \big(\mathcal{U}(\mathfrak{p})\otimes_{\mathcal{U}(\mathfrak{p})} V(\lambda)\big)\\&=\mathcal{U}(\fru^-)\otimes_{\C}V(\lambda).
\end{align*}
By the PBW theorem, the monomials $\{x_1^{m_1} \cdots x_d^{m_d} y_1^{\varepsilon_1} \cdots y_q^{\varepsilon_q} \otimes v_j\mid m_i\in\Z_{\ge 0},\varepsilon_k\in \{0,1\},1\leq j\leq r\}$ form a basis of $M_{\mathfrak{p}}(\lambda)$.
 
 Consider the filtration  on $M_{\mathfrak{p}}(\lambda)$. Then $ M_{\mathfrak{p}}(\lambda)_n=\mathcal{U}_n(\mathfrak{u^-})\otimes V(\lambda)$ is spanned by $\{x_1^{m_1} \cdots x_d^{m_d}\\y_1^{\varepsilon_1} \cdots y_q^{\varepsilon_q} \otimes v_j\mid \sum_{i=1}^d m_i+\sum_{k=1}^q\varepsilon_k\leq n,1\leq j\leq r\}$. For a fixed selection of exactly $j$ odd generators, there are $\binom{q}{j}$ possible choices. The degrees of the remaining part satisfy
\[
m_1 + \cdots + m_d \le n - j.
\]
The number of such non-negative integer solutions is $\binom{n - j + d}{d}$. Hence, for $n \ge q$, we have
\begin{align*}
  \dim M_{\mathfrak{p}}(\lambda)_n &= \dim V(\lambda)\cdot \sum_{j=0}^{q} \binom{q}{j} \binom{n - j + d}{d}\\&=\frac{\dim V(\lambda)}{d!} \sum_{j=0}^{q} \binom{q}{j} n^d + O(n^{d-1}) \\
&= \frac{2^q \dim V(\lambda)}{d!} n^d + O(n^{d-1})\\&=\frac{2^{\dim\fru_1^-} \dim V(\lambda)}{d!} n^d + O(n^{d-1}),
\end{align*}
which implies that $\GKD M_{\mathfrak{p}}(\lambda)=d=\dim\fru_0^-$ and ${\sf e}(M_{\mathfrak{p}}(\lambda))={\sf e}_d(M_{\mathfrak{p}}(\lambda))=2^{\dim\fru_1^-} \dim V(\lambda)$.
\end{proof}

\begin{proof}[Proof of Theorem \ref{main-Thm}]
$(1)\Rightarrow(2)$ Let $M_{\mathfrak{p}}(\lambda)$ be a parabolic Verma module. If $M_{\mathfrak{p}}(\lambda)$ is irreducible, from the short exact sequence
\begin{align}
    0 \to N(\lambda) \xrightarrow{\iota} M_{\mathfrak{p}}(\lambda) \xrightarrow{\pi} L(\lambda) \to 0,
\end{align}
we must have $N(\lambda)=0$ since $M_{\mathfrak{p}}(\lambda)=L(\lambda)$. Then ${\sf e}_d(M_{\mathfrak{p}}(\lambda))={\sf e}_d(N(\lambda))+{\sf e}_d(L(\lambda))={\sf e}_d(L(\lambda))$ by Lemma \ref{exact-sequence}.

$(2)\Rightarrow(3)$ By Proposition \ref{GK-e-M}, we have ${\sf e}_d(L(\lambda))={\sf e}_d(M_{\mathfrak{p}}(\lambda))=2^{\dim\fru_1^-} \dim V(\lambda)>0$ since $V(\lambda)\neq 0$. Thus $\GKD L(\lambda)=\dim\fru_0^- =\GKD M_{\mathfrak{p}}(\lambda)$ and ${\sf e}(L(\lambda))={\sf e}_d(L(\lambda))=2^{\dim\fru_1^-} \dim V(\lambda)$.

$(3)\Rightarrow(1)$ If $(\GKD L(\lambda),{\sf e}(L(\lambda)))=(\dim\fru_0^-,2^{\dim(\fru_1^-)}\dim_{\C}V(\lambda))$, then we have $\GKD L(\lambda)=\dim\fru_0^-=\GKD M_{\mathfrak{p}}(\lambda)$, hence ${\sf e}(L(\lambda))={\sf e}(M_{\mathfrak{p}}(\lambda))=2^{\dim\fru_1^-} \dim V(\lambda)$.

Suppose that $N(\lambda)\ne0$. By the PBW theorem, ordering even root vectors before odd ones yields an isomorphism of left $\mathcal U(\mathfrak u_0^-)$-modules
\[
M_{\mathfrak p}(\lambda)\simeq \mathcal U(\mathfrak u_0^-)\otimes_{\mathbb C}\Lambda(\mathfrak u_1^-)\otimes_{\mathbb C}V(\lambda).
\]
Since $\operatorname{gr} \mathcal U(\mathfrak u_0^-)\simeq S(\mathfrak u_0^-)$ is an integral domain, $\mathcal U(\mathfrak u_0^-)$ is a domain. Choose $0\ne x\in N(\lambda)$. Writing $x$ in a free $\mathcal U(\mathfrak u_0^-)$-basis, at least one coordinate is nonzero. Hence $ax=0$ implies $a=0$. The map $\mathcal U(\mathfrak u_0^-)\longrightarrow N(\lambda)$, $a\mapsto ax$, is therefore an injective homomorphism of left $\mathcal U(\mathfrak u_0^-)$-modules. The filtration of $\mathcal U(\mathfrak u_0^-)$ is contained in that of $\mathcal U(\mathfrak g)$. If $x$ lies in filtration degree $r_0$, the image of $\mathcal{U}_n(\mathfrak{u}_0^-)$ lies in $N(\lambda)_{n+r_0}$ for the induced filtration. Thus
\[
d=\GKD \mathcal U(\mathfrak u_0^-)\le\GKD N(\lambda)\le\GKD M_{\mathfrak p}(\lambda)=d.
\]
Consequently, ${\sf e}_d(N(\lambda))>0$.

Consider the short exact sequence
$$0 \to N(\lambda) \xrightarrow{\iota} M_{\mathfrak{p}}(\lambda) \xrightarrow{\pi} L(\lambda) \to 0.$$
By Lemma \ref{exact-sequence} we have $$2^{\dim\fru_1^-} \dim V(\lambda)={\sf e}_d(M_{\frp}(\lambda))={\sf e}_d(N(\lambda))+{\sf e}_d(L(\lambda))>2^{\dim\fru_1^-} \dim V(\lambda),$$
a contradiction. Hence $M_{\mathfrak{p}}(\lambda)$ is irreducible.
\end{proof}

\begin{Rem}\label{GK-homogeneous}
The argument for $(3)\Rightarrow(1)$ is not limited to the maximal proper submodule. The same proof shows that every nonzero $\frg$-submodule of $M_{\mathfrak{p}}(\lambda)$ has GK dimension $d$, that is, $M_{\mathfrak{p}}(\lambda)$ is a GK-homogeneous module. See \cite[\S 5]{KL00} for more details.
\end{Rem}

\section{Connections with the determinant formula}\label{section-conn}
\subsection{Determinant formula and irreducibility criteria}\label{subsection-determinant formula}
We recall the notation in \cite{OY18}.

Let $\mathbb{Z}^{\mathfrak{h}^*}$ denote the additive group consisting of all maps from $\mathfrak{h}^*$ to $\mathbb{Z}$. Any element $\chi \in \mathbb{Z}^{\mathfrak{h}^*}$ can be written as a formal series $\chi = \sum_{\lambda \in \mathfrak{h}^*} \chi_\lambda e^\lambda$. The support of the map $\chi$ is then defined as the set $\text{Supp}(\chi) = \{\lambda \in \mathfrak{h}^* : \chi_\lambda \neq 0\}$. For $\chi,\chi'\in\mathbb{Z}^{\mathfrak{h}^*}$, we write $\chi\preceq\chi'$ if
$\chi_\nu\leq\chi'_\nu$ for all $\nu\in\mathfrak{h}^*$. We consider the subset $\mathbb{Z}\langle\mathfrak{h}^*\rangle$ of $\mathbb{Z}^{\mathfrak{h}^*}$, which consists of those elements $\chi$ whose support is contained in a set $\bigcup_{i=1}^n \{\mu \mid \mu \leq \lambda_i\}$ for some finitely many weights $\lambda_1, \dots, \lambda_n \in \mathfrak{h}^*$. Here $\mu \le \lambda$ means $\lambda - \mu \in \mathbb{Z}_{\ge 0}\Pi$. By extending the rule $e^\lambda \cdot e^\mu = e^{\lambda+\mu}$, we can define a multiplication on $\mathbb{Z}\langle\mathfrak{h}^*\rangle$. Specifically, the product $\chi \cdot \chi'$ for $\chi, \chi' \in \mathbb{Z}\langle\mathfrak{h}^*\rangle$ is given by $(\chi \cdot \chi')_\nu = \sum_{\mu \in \mathfrak{h}^*} \chi_{\nu-\mu}\chi'_\mu$. Consequently, $\mathbb{Z}\langle\mathfrak{h}^*\rangle$ becomes an algebra with the unit $e^0 = 1$. 
Furthermore, a formal infinite sum $\sum_i \chi^i$ of elements $\chi^i \in \mathbb{Z}\langle\mathfrak{h}^*\rangle$ is well-defined if for any $\mu \in \mathfrak{h}^*$, we have $(\chi^i)_\mu = 0$ for all but finitely many $i$.
For a weight module $M = \bigoplus_{\lambda \in \mathfrak{h}^*} M^\lambda$, its character is defined as $\text{ch } M := \sum_{\lambda \in \mathfrak{h}^*} (\dim M^\lambda)e^\lambda$. In what follows, we will restrict our attention to modules belonging to the category $\mathcal{O}$ \cite{BGG71}; in such cases, we naturally have $\text{ch } M \in \mathbb{Z}\langle\mathfrak{h}^*\rangle$.

Write 
\begin{align}\label{ch-M}
    \mathfrak{P} = \frac{\prod_{\alpha \in \Delta_{1}^+}(1 + e^{-\alpha})}{\prod_{\alpha \in \Delta_{0}^+}(1 - e^{-\alpha})},\qquad \text{ch }M(\lambda)=\mathfrak{P}e^\lambda, \qquad \text{ch }M_\beta(\lambda)=\text{ch }M(\lambda)/(1+e^{-\beta}),
\end{align}
where $\beta$ is a positive odd isotropic root. The notation $\mathrm{ch}\, M_\beta(\lambda)$ here denotes the formal character in \eqref{ch-M}, no separate module realization is required. Define
\begin{align*}
P(\Delta_{\mathfrak{l}}) &:= \{ \lambda \in \mathfrak{h}^* \mid ( \lambda, \alpha^\vee ) \in \mathbb{Z} \, (\forall \alpha \in {\rm I}) \} , \\
P^+(\Delta_{\mathfrak{l}}) &:= \{ \lambda \in \mathfrak{h}^* \mid ( \lambda, \alpha^\vee ) \in \mathbb{Z}_{\geq0} \, (\forall \alpha \in {\rm I}) \} .
\end{align*}

 For $\nu\in P(\Delta_\frl)$, define
\begin{equation}\label{chi-nu}
\begin{aligned}
 \chi^{\frp}(\nu)&=\sum_{w\in W_\frl}\text{sign}(w)\text{ch } M(w\mathbin{.}\nu),\\
 \chi^{\frp}_\beta(\nu)&=\sum_{w\in W_\frl}\text{sign}(w)\text{ch } M_{w\beta}(w\mathbin{.}\nu)
       =\sum_{k\ge0}(-1)^k\chi^{\frp}(\nu-k\beta).
\end{aligned}
\end{equation}
Here $\text{sign}(w)=(-1)^{\ell(w)}$. Then for $\lambda\in P^+(\Delta_{\mathfrak{l}})$ and $\mu\leq\lambda$, let $D(\lambda;\mu)$ be the determinant of the contravariant form on the $\mu$-weight space of $M_\frp(\lambda)$. By \cite[Theorem 1]{OY18}, $D(\lambda;\mu)=cD_1D_2D_3$, where $c\neq0$ and depends only on $\lambda-\mu$, and
\begin{align*}
D_1 &:= \prod_{\beta \in \overline{\Delta}_{\mathfrak{u},0}} \prod_{r=1}^{\infty} \left( (\lambda + \rho, \beta) - \frac{r}{2}(\beta, \beta) \right)^{\chi^{\mathfrak{p}}(\lambda - r\beta)_\mu} , \\
D_2 &:= \prod_{\beta \in \Delta_{1}^+ \setminus \overline{\Delta}_{1}^+} \prod_{r=1}^{\infty} \left( (\lambda + \rho, \beta) - \frac{2r - 1}{2}(\beta, \beta) \right)^{\chi^{\mathfrak{p}}(\lambda - (2r - 1)\beta)_\mu} , \\
D_3 &:= \prod_{\beta \in \overline{\Delta}_{1}^+} (\lambda + \rho, \beta)^{\chi^{\mathfrak{p}}_\beta(\lambda - \beta)_\mu} .
\end{align*}

The exponents can be negative as in \cite[Remark 3]{OY18}. When $(\alpha,\alpha)\neq 0$ put $n_\alpha=(\lambda+\rho,\alpha^\vee)$ and set $\Psi_\lambda = \Psi_{\lambda, \text{non-iso}} \cup \Psi_{\lambda, \text{iso}}$, where
\begin{align*}
\Psi_{\lambda, \text{non-iso}} &= \{ \alpha \in \overline{\Delta}_{\mathfrak{u}, 0} \mid n_\alpha \in \mathbb{Z}_{>0} \} \cup \{ \alpha \in \Delta_{1}^+ \setminus \overline{\Delta}_{1}^+ \mid n_\alpha \in 2\mathbb{Z}_{\geq 0} + 1 \}, \\
\Psi_{\lambda, \text{iso}} &= \{ \alpha' \in \overline{\Delta}_{1}^+ \mid (\lambda + \rho, \alpha') = 0 \}.
\end{align*}
If $\alpha\in\Psi_{\lambda, \text{non-iso}}$, one has $s_\alpha\mathbin{.}\lambda=\lambda-n_\alpha\alpha$.

Let $E=\{\eta\in\mathfrak h^*\mid(\eta,\gamma^\vee)=0\text{ for all }\gamma\in{\rm I}\}$. For $\alpha\in\Delta_{\mathfrak u}$, define $\ell_\alpha\in E^*$ by $\ell_\alpha(\eta)=(\eta,\alpha)$.
Each $\ell_\alpha$ is nonzero. Choose pairwise non-proportional representatives $p_1,\ldots,p_n\in E^*$ for the lines spanned by $\ell_\alpha$ and let $i(\alpha)$ denote the class. For each $i$, choose $\alpha_i\in\Delta_{\mathfrak u}$ with $i(\alpha_i)=i$ and put
\begin{align*}
 \Delta^i&=(\mathbb Q\Delta_{\mathfrak l}+\mathbb Q\alpha_i)\cap\Delta,\\
 \Psi_\lambda^i&=\Psi_\lambda\cap\Delta^i,  \\
 \Psi_{\lambda,*}^i&=\Psi_{\lambda,*}\cap\Delta^i\quad(*=\mathrm{non}\text{-}\mathrm{iso},\mathrm{iso})
\end{align*}
The sets $\Delta^i \cap \Delta_{\mathfrak{u}}$ are precisely the proportionality classes defined above. Indeed, the restriction of the form to the complex span of the Levi roots is nondegenerate, and $E$ is its orthogonal complement. The images of $\alpha \in \Delta_{\mathfrak{u}}$ in the quotient by this span have nonnegative integral coordinates in the basis given by the images of $\Pi \setminus \mathrm{I}$. Hence proportional images are positive rational multiples of each other.
\begin{equation}\label{J-lambda}
    \begin{aligned}
\mathcal{J}_{\lambda}^{i} &= \sum_{\alpha \in \Psi_{\lambda, \text{non-iso}}^{i}} \chi^{\mathfrak{p}}(s_{\alpha} \cdot \lambda) + \sum_{\alpha \in \Psi_{\lambda, \text{iso}}^{i}} \chi_{\alpha}^{\mathfrak{p}}(\lambda - \alpha), \\
\mathcal{J}_{\lambda}& = \sum_{i} \mathcal{J}_{\lambda}^{i} = \sum_{\alpha \in \Psi_{\lambda, \text{non-iso}}} \chi^{\mathfrak{p}}(s_{\alpha} \cdot \lambda) + \sum_{\alpha \in \Psi_{\lambda, \text{iso}}} \chi_{\alpha}^{\mathfrak{p}}(\lambda - \alpha).
\end{aligned}
\end{equation}
Then $M_\frp(\lambda)$ is irreducible if $\Psi_\lambda=\varnothing$. More generally,  we have the following Lemma.

\begin{Lem}{\cite[Theorems 2 and 3]{OY18}}\label{reducible-OY}
The following conditions are equivalent.
\begin{enumerate}
    \item The parabolic Verma module $M_{\mathfrak{p}}(\lambda)$ is irreducible.

    \item $\mathcal{J}_{\lambda}^{i}=0$ for every $i$.

    \item $\mathcal{J}_{\lambda}=0$.
\end{enumerate}
\end{Lem}

\subsection{Levi characters}

For $\nu \in P(\Delta_{\mathfrak{l}})$, define
\[
\mathcal C_{\mathfrak{l}}(\nu) = \frac{\sum_{w \in W_{\mathfrak{l}}} \operatorname{sign}(w) e^{w \cdot \nu}}{\prod_{\gamma \in \Delta_{\mathfrak{l}}^+} (1 - e^{-\gamma})} , \qquad 
\mathcal{D}_{\mathfrak{l}}(\nu) = \prod_{\gamma \in \Delta_{\mathfrak{l}}^+} \frac{( \nu + \rho, \gamma^\vee )}{( \rho_{\mathfrak{l}}, \gamma^\vee )}.
\]

\begin{Prop}\label{coff}
  One has  $\sum_\mu\bigl(\mathcal C_{\mathfrak l}(\nu)\bigr)_\mu=\mathcal D_{\mathfrak l}(\nu)$.
\end{Prop}
\begin{proof}
    \begin{enumerate}
    \item If there exists $\gamma\in\Delta_\frl^+$ such that $(\nu+\rho,\gamma^{\vee})=0$, then $\mathcal D_{\mathfrak l}(\nu)=0$. For $w\in W_\frl$, we have
    \[
(ws_\gamma)\cdot\nu=w\bigl(s_\gamma(\nu+\rho)\bigr)-\rho=w\cdot\nu.
\]
Hence $\mathcal C_{\mathfrak l}(\nu)=0$ and $\sum_\mu\bigl(\mathcal C_{\mathfrak l}(\nu)\bigr)_\mu=0$ since $\operatorname{sign}(ws_\gamma)=-\operatorname{sign}(w)$.

\item If $(\nu+\rho,\gamma^{\vee})\neq0$ for all $\gamma\in\Delta_\frl^+$, take $w\in W_\frl$ such that $(w(\nu+\rho),\gamma^{\vee})>0$ for $\gamma\in\Delta_\frl^+$. Then $w\cdot\nu$ is $\Delta_\frl$-dominant integral. The Weyl character formula gives
\[
\begin{aligned}
\operatorname{ch}V(w\cdot\nu)
&=\frac{\displaystyle\sum_{u\in W_{\mathfrak l}}
   \operatorname{sign}(u)e^{(uw)\cdot\nu}}
  {\displaystyle\prod_{\gamma\in\Delta_{\mathfrak l}^{+}}(1-e^{-\gamma})}\\
&=\operatorname{sign}(w)
  \frac{\displaystyle\sum_{u\in W_{\mathfrak l}}
   \operatorname{sign}(u)e^{u\cdot\nu}}
  {\displaystyle\prod_{\gamma\in\Delta_{\mathfrak l}^{+}}(1-e^{-\gamma})}=\operatorname{sign}(w)\mathcal C_{\mathfrak l}(\nu).
\end{aligned}
\]
Then
\begin{align*}
\sum_\mu\bigl(\mathcal C_{\mathfrak l}(\nu)\bigr)_\mu&=\sum_\mu\bigl(\operatorname{sign}(w)\operatorname{ch}V(w\cdot\nu)\bigr)_\mu\\&=\operatorname{sign}(w)\sum_\mu\dim V(w\cdot\nu)_\mu \\&
=\operatorname{sign}(w)\dim V(w\cdot\nu)\\&=\operatorname{sign}(w)\bigg(\prod_{\gamma \in \Delta_\frl^+} \frac{( w(\nu + \rho), \gamma^\vee )}{( \rho_\frl, \gamma^\vee )}\bigg)\\&=
\mathrm{sign}(w)\bigg(\mathrm{sign}(w) \prod_{\gamma \in \Delta_\frl^+} \frac{( \nu + \rho, \gamma^\vee )}{( \rho_\frl, \gamma^\vee )}\bigg) = \mathcal{D}_\frl(\nu).
\end{align*}

\end{enumerate}
\end{proof}
For ${\rm J}\subseteq \Delta_1^+$, write $\beta_{\rm J}=\sum_{\beta\in{\rm J}}\beta$.

\begin{Lem}\label{Bn-chi-nu}
    Let $\mathfrak P_\fru=\prod_{\gamma \in \Delta_{\mathfrak{u},0}}(1-e^{-\gamma})$. Then for $\nu \in P(\Delta_{\mathfrak{l}})$ and $\alpha \in \overline{\Delta}_1^+$, we have
    \begin{align*}
\mathfrak P_{\fru}\chi^{\mathfrak{p}}(\nu) &=\mathcal C_{\mathfrak{l}}(\nu) \prod_{\beta \in \Delta_{1}^+} (1 + e^{-\beta})=\sum_{{\rm J} \subseteq \Delta_{1}^+}\mathcal C_{\mathfrak{l}}(\nu - \beta_{\rm J}), \\
\mathfrak P_{\fru}\chi^{\mathfrak{p}}_{\alpha}(\nu) &= \sum_{{\rm J} \subseteq \Delta_{1}^+ \setminus \{\alpha\}} \mathcal C_{\mathfrak{l}}(\nu - \beta_{{\rm J}}).
\end{align*}
\end{Lem}
\begin{proof}
    \begin{align*}
        \mathfrak P_{\fru}\chi^{\mathfrak{p}}(\nu) &=\prod_{\gamma \in \Delta_{\mathfrak{u},0}}(1-e^{-\gamma})\cdot\sum_{w\in W_\frl}\text{sign}(w)\text{ch }M(w\cdot\nu)\\&=\prod_{\gamma \in \Delta_{\mathfrak{u},0}}(1-e^{-\gamma})\cdot\sum_{w\in W_\frl}\text{sign}(w)\frac{\prod_{\alpha \in \Delta_{1}^+}(1 + e^{-\alpha})}{\prod_{\alpha \in \Delta_{0}^+}(1 - e^{-\alpha})}e^{w\cdot\nu}\quad\text{by }\eqref{ch-M}\\&=\sum_{w\in W_\frl}\text{sign}(w)e^{w\cdot\nu}\frac{\prod_{\alpha \in \Delta_{1}^+}(1 + e^{-\alpha})}{\prod_{\alpha \in \Delta_{\frl}^+}(1 - e^{-\alpha})} \qquad\qquad\text{since } \Delta_{\fru,0}=\Delta_\fru\cap\Delta_0\\&=\mathcal C_{\mathfrak{l}}(\nu) \prod_{\beta \in \Delta_{1}^+} (1 + e^{-\beta})\\&=\frac{\displaystyle\sum_{w\in W_{\mathfrak l}}
\operatorname{sign}(w)e^{w\cdot\nu}\prod_{\beta\in\Delta_{1}^{+}}(1+e^{-\beta})
}{\displaystyle\prod_{\gamma\in\Delta_{\mathfrak l}^{+}}(1-e^{-\gamma})}\\&=\frac{\displaystyle\sum_{w\in W_{\mathfrak l}}
\operatorname{sign}(w)e^{w\cdot\nu}\prod_{\beta\in\Delta_{1}^{+}}(1+e^{-w\beta})
}{\displaystyle\prod_{\gamma\in\Delta_{\mathfrak l}^{+}}(1-e^{-\gamma})}\qquad\text{since }W_\frl \beta\subseteq\Delta_1^+\\&=\frac{\displaystyle\sum_{w\in W_{\mathfrak l}}\sum_{{\rm J}\subseteq\Delta_{1}^{+}}
\operatorname{sign}(w)e^{w\cdot(\nu-\beta_{\rm J})}}{\displaystyle\prod_{\gamma\in\Delta_{\mathfrak l}^{+}}(1-e^{-\gamma})}\qquad\text{since }w\cdot\nu-w\beta_{\rm J}=w\cdot(\nu-\beta_{\rm J})\\&=\sum_{{\rm J} \subseteq \Delta_{1}^+}\mathcal C_{\mathfrak{l}}(\nu - \beta_{\rm J}).
    \end{align*}

\begin{align*}
   \mathfrak P_{\fru}\chi^{\mathfrak{p}}_{\alpha}(\nu) &= \prod_{\gamma \in \Delta_{\mathfrak{u},0}}(1-e^{-\gamma})\cdot \sum_{w\in W_\frl}\text{sign}(w)\text{ch }M_{w\alpha}(w\cdot\nu)\\&=\prod_{\gamma \in \Delta_{\mathfrak{u},0}}(1-e^{-\gamma})\cdot \sum_{w\in W_\frl}\text{sign}(w)\frac{\mathfrak P}{1+e^{-w\alpha}}e^{w\cdot\nu}\quad\:\:\:\text{by }\eqref{ch-M}\\&=\sum_{w\in W_\frl}\text{sign}(w)e^{w\cdot\nu}\frac{\prod_{\beta \in \Delta_{1}^+}(1 + e^{-\beta})}{(1+e^{-w\alpha})\prod_{\beta \in \Delta_{\frl}^+}(1 - e^{-\beta})}\qquad\text{since } \Delta_{\fru,0}=\Delta_\fru\cap\Delta_0\\&=\sum_{w\in W_\frl}\text{sign}(w)e^{w\cdot\nu}\frac{\prod_{\beta \in \Delta_{1}^+}(1 + e^{-w\beta})}{(1+e^{-w\alpha})\prod_{\beta \in \Delta_{\frl}^+}(1 - e^{-\beta})}\qquad\text{since }W_\frl \beta\subseteq\Delta_1^+\\&=\sum_{w\in W_\frl}\text{sign}(w)e^{w\cdot\nu}\frac{\prod_{\beta \in \Delta_{1}^+\setminus \{\alpha\} }(1 + e^{-w\beta})}{\prod_{\beta \in \Delta_{\frl}^+}(1 - e^{-\beta})}\\&=\sum_{w\in W_\frl}\text{sign}(w)e^{w\cdot\nu}\frac{\sum_{{\rm J} \subseteq \Delta_{1}^+\setminus \{\alpha\} }e^{-w\beta_{\rm J}}}{\prod_{\beta \in \Delta_{\frl}^+}(1 - e^{-\beta})}\\&=\sum_{{\rm J} \subseteq \Delta_{1}^+\setminus \{\alpha\} }\frac{\sum_{w\in W_\frl}\text{sign}(w)e^{w\cdot(\nu-\beta_{\rm J})}}{\prod_{\beta \in \Delta_{\frl}^+}(1 - e^{-\beta})}\\&=\sum_{{\rm J} \subseteq \Delta_{1}^+ \setminus \{\alpha\}} \mathcal C_{\mathfrak{l}}(\nu - \beta_{{\rm J}}).
\end{align*}
    
\end{proof}

 Define $I_\alpha$ for $\alpha \in \overline{\Delta}_1^+$ and $\lambda \in P(\Delta_{\mathfrak{l}})$ and $\Theta_i, \Theta$ for $\lambda \in P^+(\Delta_{\mathfrak{l}})$, by 
 \begin{equation}
     \begin{aligned}\label{constant}
I_\alpha(\lambda)&=\sum_{{\rm J} \subseteq \Delta_{1}^+ \setminus \{\alpha\}} \mathcal{D}_{\mathfrak{l}}(\lambda - \alpha - \beta_{{\rm J}})\\
\Theta_i(\lambda) &= 2^{\dim \fru_1^-} \sum_{\alpha \in \Psi_{\lambda, \text{non-iso}}^i} \mathcal{D}_{\mathfrak{l}}(s_\alpha \cdot \lambda) + \sum_{\alpha \in \Psi_{\lambda, \text{iso}}^i}I_\alpha(\lambda),\\
\Theta(\lambda) &= \sum_i \Theta_i(\lambda)=2^{\dim \fru_1^-}  \sum_{\alpha \in \Psi_{\lambda, \text{non-iso}}} \mathcal{D}_{\mathfrak{l}}(s_\alpha \cdot \lambda) + \sum_{\alpha \in \Psi_{\lambda, \text{iso}}} I_\alpha(\lambda).
\end{aligned}
 \end{equation}

\begin{Prop}\label{Theta-i(lambda)}
    We have
    \[
\Theta_i(\lambda) = \sum_{\mu} (\mathfrak P_{\fru}\mathcal{J}_\lambda^i)_\mu, \qquad 
\Theta(\lambda) = \sum_{\mu} (\mathfrak P_{\fru}\mathcal{J}_\lambda)_\mu .
\]
\end{Prop}
\begin{proof}
 By Proposition \ref{coff} and Lemma \ref{Bn-chi-nu} we have 
    \begin{align*}
        \sum_\mu\bigl(\mathfrak P_{\fru}\chi^{\mathfrak p}(\nu)\bigr)_\mu&=2^{\dim \fru_1^-}\mathcal D_{\mathfrak l}(\nu),\\
        \sum_\mu\bigl(\mathfrak P_{\fru}\chi_\alpha^{\mathfrak p}(\lambda-\alpha)\bigr)_\mu&=\sum_{{\rm J}\subseteq\Delta_{1}^{+}\setminus\{\alpha\}}\mathcal D_{\mathfrak l}(\lambda-\alpha-\beta_{\rm J})=I_\alpha(\lambda).
    \end{align*}
Hence
\begin{align*}
    \sum_\mu(\mathfrak P_{\fru}\mathcal J_\lambda^i)_\mu&=2^{\dim \fru_1^-}\sum_{\alpha\in\Psi_{\lambda,\mathrm{non\text{-}iso}}^i}
   \mathcal D_{\mathfrak l}(s_\alpha\cdot\lambda)+\sum_{\alpha\in\Psi_{\lambda,\mathrm{iso}}^i}
   I_\alpha(\lambda)=\Theta_i(\lambda),\\
   \sum_{\mu} (\mathfrak P_{\fru}\mathcal{J}_{\lambda})_{\mu} &= \sum_{i} \sum_{\mu} (\mathfrak P_{\fru}\mathcal{J}_{\lambda}^{i})_{\mu} = \sum_{i} \Theta_i(\lambda) = \Theta(\lambda).
\end{align*}

\end{proof}

\begin{Thm}\label{theta-reducibility}
For every $i$, $\Theta_i(\lambda)\in \Z_{\geq0}$ and 
    $$\Theta_i(\lambda)=0\Longleftrightarrow\mathcal J_\lambda^i=0.$$
    In particular, $M_\frp(\lambda)$ is irreducible if and only if $\Theta(\lambda)=0$.
\end{Thm}

\subsection{Jantzen filtration}\label{subsection-Jantzen filtration}
Following the construction in \cite[\S 2.1--\S2.2]{SZ12}, fix $\xi\in E$ such that $(\xi,\alpha)\neq 0$
for all $\alpha\in\Delta_{\mathfrak{u}}$. Let $R=\mathbb{C}[[t]]$ and regard $R$ as a
$\mathfrak{p}$-module via $ hf=t\xi(h)f$, $xf=0$, for all $f\in R$, $h\in\mathfrak{h}$, and
$x\in\mathfrak{g}^{\alpha}\subseteq\mathfrak{p}$, where $\alpha\in\Delta$. Then we can deform the highest weight $\lambda$ to $\lambda+t\xi$ over $R=\mathbb{C}[[t]]$. Equip $V(\lambda)\otimes_{\mathbb{C}}R$ with the diagonal $\mathfrak{p}$-action and define the parabolic Verma module
\[
\mathcal{M}=\mathcal{U}(\mathfrak{g})\otimes_{\mathcal{U}(\mathfrak{p})}\big(V(\lambda)
\otimes_{\mathbb{C}}R\big).
\]
Let
\[
\langle\, ,\,\rangle:\mathcal{M}\times\mathcal{M}\longrightarrow R
\]
be the contravariant $R$-bilinear form normalized by $\langle v_\lambda,v_\lambda\rangle=1$,
where $v_\lambda$ is a highest weight generator of $\mathcal{M}$. For each $k\in\mathbb{Z}_{\geq0}$, set
\[
\mathcal{M}^k=\{x\in\mathcal{M}\mid\langle x,\mathcal{M}\rangle\subseteq t^kR\}.
\]
For $i\geq 1$, denote $M_\frp(\lambda)^i=\frac {\mathcal M^i+t\mathcal M}{t\mathcal M}\simeq \frac{\mathcal{M}^i}{t\mathcal{M}^{i-1}}$. The isomorphism holds since $\mathcal{M}^i \cap t\mathcal{M} = t\mathcal{M}^{i-1}$. This gives the {\it Jantzen filtration}
\[
M_{\mathfrak{p}}(\lambda)=M_{\mathfrak{p}}(\lambda)^0\supseteq M_{\mathfrak{p}}(\lambda)^1\supseteq M_{\mathfrak{p}}(\lambda)^2\supseteq\cdots.
\]
In particular, $M_{\mathfrak{p}}(\lambda)^1=N(\lambda)$ is the maximal proper submodule of $M_{\mathfrak{p}}(\lambda)$.

\begin{Prop}\label{chX}
    Let $X$ be a subquotient of $M_{\mathfrak{p}}(\lambda)$ and set $d = \dim \mathfrak{u}_0^-$. Then $\mathfrak P_{\fru} \operatorname{ch} X$ has finite support and
$$
\sum_{\mu} (\mathfrak P_{\fru} \operatorname{ch} X)_{\mu} = {\sf e}_d(X). 
$$
\end{Prop}
\begin{proof}
    Denote $\frp_0=\frp\cap\frg_0=\frl\oplus\fru_0$. For $\lambda\in P^+(\Delta_\frl)$, consider the parabolic Verma module $M_{\frp_0}(\lambda)$ over $\frg_0$:
    $$M_{\frp_0}(\lambda):=\mathcal U(\frg_0)\otimes_{\mathcal U(\frp_0)}V(\lambda).$$
    Denote the irreducible quotient of $M_{\frp_0}(\lambda)$ by $L_{0}(\lambda)$. The roots in \(\mathrm{I}\) are simple for \(\Delta_0^+\), so \(\mathfrak{p}_0\) is a standard parabolic subalgebra of \(\mathfrak{g}_0\). By PBW, \(M_{\mathfrak{p}}(\lambda)\) is finitely generated over \(\mathcal{U}(\mathfrak{g}_0)\), and its subquotients over \(\mathfrak{g}_0\) are finitely generated since \(\mathcal{U}(\mathfrak{g}_0)\) is Noetherian. The action of \(\mathfrak{l}\) on \(\mathcal{U}(\mathfrak{u}^-) \otimes V(\lambda)\) is locally finite: the adjoint action of \(\mathfrak{l}\) preserves \(\mathfrak{u}^-\) and each finite-dimensional PBW filtration space. Moreover, \(\mathfrak{u}_0\) acts locally finitely, since the weight spaces are finite-dimensional and the support is contained in \(\lambda - \mathbb{Z}_{\ge 0}\Pi\). Thus, by PBW for \(\mathfrak{p}_0 = \mathfrak{l} \oplus \mathfrak{u}_0\), the action of \(\mathfrak{p}_0\) is locally finite. Since $X$ is a subquotient of $M_{\mathfrak{p}}(\lambda)$, upon restricting to a $\mathfrak{g}_{0}$-module, we have $X \in \mathcal{O}^{\mathfrak{p}_{0}}$. Then $X$ has finite length by \cite{Hum08}, and we have
$$[X] = \sum_{\mu \in P^{+}(\Delta_{\mathfrak{l}})} [X : L_{0}(\mu)][L_{0}(\mu)].$$
Moreover, by additivity in the Grothendieck group in \cite[Definition 1.5.8]{EGNO15}, we have
\[
[M_{\mathfrak{p}_{0}}(\lambda)] =[L_{0}(\lambda)] +\sum_{\mu<\lambda}[M_{\mathfrak{p}_{0}}(\lambda):
L_{0}(\mu)] [L_{0}(\mu)].
\]
Each block of the parabolic category $\mathcal{O}^{\mathfrak{p}_0}$ has finitely many highest weights (the semisimple-part central character fixes a finite Weyl orbit, and the center of $\mathfrak{g}_0$ acts by fixed scalars). The preceding change-of-basis matrix within a block, ordered by the highest-weight order, is unitriangular and hence has an integral inverse. It follows that $[L_0(\mu)] = \sum_\lambda b_{\mu,\lambda}[M_{\mathfrak{p}_0}(\lambda)]$ for $b_{\mu,\lambda} \in \mathbb{Z}$, where only finitely many $b_{\mu,\lambda}$ are nonzero for each fixed $\mu$. Then we have
\begin{align*}
[X]&=\sum_\mu[X:L_{0}(\mu)][L_{0}(\mu)]\\&=\sum_\mu[X:L_{0}(\mu)]\sum_\lambda b_{\mu,\lambda}
[M_{\mathfrak p_{0}}(\lambda)]\\&=\sum_\lambda\left(\sum_\mu[X:L_{0}(\mu)]b_{\mu,\lambda}\right)
[M_{\mathfrak p_{0}}(\lambda)]\\&=\sum_\lambda a_\lambda[M_{\mathfrak p_{0}}(\lambda)],
\end{align*}
where $a_\lambda=\sum_\mu[X:L_{0}(\mu)]b_{\mu,\lambda}\in\Z$, and only finitely many $a_\lambda$ are nonzero. Hence $\text{ch }X=\sum_\lambda a_\lambda\text{ch }M_{\mathfrak p_{0}}(\lambda)$ by \cite[\S 1.15]{Hum08} and
\[
\begin{aligned}
\mathfrak P_{\fru}\operatorname{ch}X
&=\sum_\lambda a_\lambda \mathfrak P_{\fru}
\operatorname{ch}M_{\mathfrak p_0}(\lambda)\\
&=\sum_\lambda a_\lambda\operatorname{ch}V(\lambda).
\end{aligned}
\]
Every object of \(\mathcal{O}^{\mathfrak{p}_0}\) has GK dimension at most \(d\), since it has finite length and each simple object is a quotient of a parabolic Verma module of GK dimension \(d\). Thus Lemma \ref{exact-sequence} makes \(\mathsf{e}_d\) an additive function on its Grothendieck group. Then the result follows from
\begin{align*}
\sum_\mu(\mathfrak P_{\fru}\operatorname{ch}X)_\mu&=\sum_\lambda a_\lambda\dim_{\mathbb C}V(\lambda)\\&=\sum_\lambda a_\lambda{\sf e}_d (M_{\frp_0}(\lambda))\\&={\sf e}_d (X).
\end{align*}

\end{proof}

\begin{Lem}\label{3}
One has  $\sum_{k \ge 1} \mathrm{ch} M_{\mathfrak{p}}(\lambda)^k = \mathcal{J}_\lambda$. Only finitely many of the submodules in this sum are nonzero.
\end{Lem}
\begin{proof}
Define ${\sf deg}(f(t)):=\min\{i\mid a_i\neq 0\}$ with $f(t)={\sum_{i\geq i_0}} a_it^i\in  {\mathbb C((t))^\times}$.  {This is the $t$-adic valuation, extended to the fraction field to allow for the possibly negative exponents in the determinant formula.} Fix $\xi\in E$ such that $(\xi,\alpha)\neq 0$ for all $\alpha\in\Delta_{\mathfrak{u}}$.  {By PBW, each deformed weight space of $\mathcal M$ is a finite free $R$-module. Since $\xi\in E$, the Levi highest-weight labels are unchanged and $w\xi=\xi$ for $w\in W_\frl$; hence all the exponents at weight $\mu+t\xi$ agree with the exponents at $\mu$ before deformation.} By \cite[Theorem 1]{OY18}  {applied by polynomial base change,} we have \[
D(\lambda+t\xi;\mu+t\xi)\neq0.
\] 
 {Indeed, each factor of the determinant is a nonzero affine polynomial in $t$, of valuation one if its constant term vanishes and zero otherwise.} Then \cite[Lemma 5]{OY18} gives
\begin{align*}
    \sum_{k \ge 1} \dim_{\mathbb{C}} (M_{\mathfrak{p}}(\lambda)^k)_{\mu} &= {\sf deg } (D(\lambda + t\xi; \mu + t\xi))\\&={\sf deg } (D_1)+{\sf deg }(D_2)+{\sf deg }(D_3)\\&=\sum_{\alpha\in\Psi_{\lambda,\mathrm{non\text{-}iso}}}
\chi^{\mathfrak p}(s_\alpha\cdot\lambda)_\mu+\sum_{\alpha\in\Psi_{\lambda,\mathrm{iso}}}
\chi_\alpha^{\mathfrak p}(\lambda-\alpha)_\mu\\&=(\mathcal J_\lambda)_\mu .
\end{align*}
It implies that $\sum_{k \ge 1} \mathrm{ch} M_{\mathfrak{p}}(\lambda)^k = \mathcal{J}_\lambda$. 
$\bigl(M_{\mathfrak p}(\lambda)^k\bigr)_\mu = 0$ for each fixed weight $\mu$ and all sufficiently large $k$. Hence $\bigcap_{k \ge 1} M_{\mathfrak p}(\lambda)^k = 0$. Since $M_{\mathfrak p}(\lambda)$ has finite length over $\mathfrak g_0$, the filtration stabilizes at zero, so only finitely many terms in the sum are nonzero.

\end{proof}

\begin{proof}[Proof of Theorem \ref{theta-reducibility}]
Fix $i$ and consider $\lambda+\ker p_i\subseteq\lambda+E$. By the definition of $p_i$, for every
$\lambda'\in\lambda+\ker p_i$ and every $\alpha\in\Delta_{\mathfrak u}$ with $i(\alpha)=i$, we have
\[
(\lambda'+\rho,\alpha)=(\lambda+\rho,\alpha).
\]
On the other hand, since $p_i$ and $p_j$ are not proportional for $j\neq i$, we have $p_j|_{\ker p_i}\neq 0$. Choose
\[
    \lambda^{(i)}\in\lambda+\ker p_i
\]
outside all the hyperplanes defined by the conditions for membership in $\Psi_{\lambda^{(i)}}^j$ with $j \neq i$. These impose one of countably many values on a nonconstant affine function, namely a positive integer, a positive odd integer or zero, according to the root type. If other classes occur, a line in $\lambda + \ker p_i$ with direction outside the finitely many kernels of $p_j|_{\ker p_i}$ meets these hyperplanes in at most countably many points. Hence a choice exists over $\mathbb{C}$. If $\dim E = 1$, we take $\lambda^{(i)}=\lambda$. By construction we have
\[
\Psi_{\lambda^{(i)},\mathrm{non\text{-}iso}}=\Psi_{\lambda,\mathrm{non\text{-}iso}}^i,
\qquad\Psi_{\lambda^{(i)},\mathrm{iso}}=\Psi_{\lambda,\mathrm{iso}}^i,
\]
and
\[
(\lambda^{(i)}+\rho,\alpha^\vee)=(\lambda+\rho,\alpha^\vee)=n_\alpha
\]
for every $\alpha\in\Psi_{\lambda,\mathrm{non\text{-}iso}}^i$. Moreover, since $\lambda^{(i)}-\lambda\in E$, we have $ (\lambda^{(i)},\gamma^\vee) =(\lambda,\gamma^\vee)$ for every $\gamma\in{\rm I}$.
In particular, $\lambda^{(i)}\in P^+(\Delta_{\mathfrak l})$.

By the definition of $E$, the difference $\lambda^{(i)}-\lambda$ is fixed by $W_{\mathfrak l}$.
Hence
\[
w\cdot(\nu+\lambda^{(i)}-\lambda)=w\cdot\nu+\lambda^{(i)}-\lambda
\]
for every $w\in W_{\mathfrak l}$. It follows from \eqref{chi-nu} that
\[
    \begin{aligned}
        \chi^{\mathfrak p}(\nu+\lambda^{(i)}-\lambda)&=e^{\lambda^{(i)}-\lambda} \chi^{\mathfrak p}(\nu),\\\chi_\alpha^{\mathfrak p}(\nu+\lambda^{(i)}-\lambda)&=e^{\lambda^{(i)}-\lambda}
        \chi_\alpha^{\mathfrak p}(\nu).
    \end{aligned}
\]
Furthermore, for every $\alpha\in\Psi_{\lambda,\mathrm{non\text{-}iso}}^i$, we have
\[
    \begin{aligned}
        s_\alpha\cdot\lambda^{(i)}=\lambda^{(i)}-n_\alpha\alpha=s_\alpha\cdot\lambda+\lambda^{(i)}-\lambda.
    \end{aligned}
\]
Therefore, by \eqref{J-lambda},
\[
    \begin{aligned}
        \mathcal J_{\lambda^{(i)}}
        &=
        \sum_{\alpha\in
        \Psi_{\lambda,\mathrm{non\text{-}iso}}^i}
        \chi^{\mathfrak p}(s_\alpha\cdot\lambda^{(i)})
        +
        \sum_{\alpha\in\Psi_{\lambda,\mathrm{iso}}^i}
        \chi_\alpha^{\mathfrak p}(\lambda^{(i)}-\alpha)\\
        &=e^{\lambda^{(i)}-\lambda}\mathcal J_\lambda^i.
    \end{aligned}
\]
By Lemma \ref{3}, we obtain
\[
   \mathcal J_\lambda^i
    =e^{\lambda-\lambda^{(i)}}\mathcal J_{\lambda^{(i)}}
    =e^{\lambda-\lambda^{(i)}}
    \sum_{k\geq1}
    \operatorname{ch}M_{\mathfrak p}(\lambda^{(i)})^k.
\]
Since multiplication by $e^{\lambda-\lambda^{(i)}}$ merely translates the weights and preserves the
coefficient sum of a formal character with finite support, Propositions \ref{Theta-i(lambda)} and \ref{chX} give
\begin{equation}
    \begin{aligned}\label{Theta(lambda)}
        \Theta_i(\lambda)
        &=\sum_\mu(\mathfrak P_\fru\mathcal J_\lambda^i)_\mu\\
        &=\sum_\mu(\mathfrak P_\fru\mathcal J_{\lambda^{(i)}})_\mu\\
        &=\sum_{k\geq1}\sum_\mu
        \left(
            \mathfrak P_\fru\operatorname{ch}
            M_{\mathfrak p}(\lambda^{(i)})^k
        \right)_\mu\\
        &=\sum_{k\geq1}
        {\sf e}_d\left(M_{\mathfrak p}(\lambda^{(i)})^k\right).
    \end{aligned}
\end{equation}


Since each summand on the right-hand side is a nonnegative integer, so is $\Theta_i(\lambda)$.
Moreover, by the argument in the proof of Theorem \ref{main-Thm}, every nonzero submodule of
$M_{\mathfrak p}(\lambda^{(i)})$ has GK dimension $d$. Consequently,
\[
    {\sf e}_d\left(M_{\mathfrak p}(\lambda^{(i)})^k\right)>0
\]
whenever $M_{\mathfrak p}(\lambda^{(i)})^k\neq0$. It follows that
\[
    \begin{aligned}
    \Theta_i(\lambda)=0&\Longleftrightarrow M_{\mathfrak p}(\lambda^{(i)})^k=0\quad\text{for all }k\geq1\\&\Longleftrightarrow \mathcal J_{\lambda^{(i)}}=0\\&\Longleftrightarrow \mathcal J_\lambda^i=0.
    \end{aligned}
\]
Finally, since $\Theta(\lambda)=\sum_i\Theta_i(\lambda)$ and $\Theta_i(\lambda)\geq0$ for every $i$,
Lemma \ref{reducible-OY} implies that
\[
    \begin{aligned}
\Theta(\lambda)=0&\Longleftrightarrow\Theta_i(\lambda)=0\quad\text{for all }i\\&\Longleftrightarrow
\mathcal J_\lambda^i=0\quad\text{for all }i\\&\Longleftrightarrow M_{\mathfrak p}(\lambda)\text{ is irreducible}.
    \end{aligned}
\]
This completes the proof.

\end{proof}

\subsection{Bernstein degree}
\begin{Lem}\label{lem-theta=e}
    For the Jantzen filtration as in Lemma \ref{3}, we have
    \begin{align}\label{4}
\Theta(\lambda) = \sum_{k \geq 1} {\sf e}_d(M_{\mathfrak{p}}(\lambda)^k), \qquad {\sf e}_d(N(\lambda)) = 2^{\dim \mathfrak{u}_1^-} \dim_{\mathbb{C}} V(\lambda) - {\sf e}_d(L(\lambda)).
\end{align}
In particular,
\begin{align}\label{5}
\max\{0, 2^{\dim \mathfrak{u}_1^-} \dim_{\mathbb{C}} V(\lambda) - \Theta(\lambda)\} \leq {\sf e}_d(L(\lambda)) \leq 2^{\dim \mathfrak{u}_1^-} \dim_{\mathbb{C}} V(\lambda).
\end{align}
 $\Theta(\lambda)={\sf e}_d(N(\lambda))$ precisely when $M_{\mathfrak{p}}(\lambda)^2 = 0$.
\end{Lem}
\begin{proof}
    \eqref{4} follows from Proposition \ref{Theta-i(lambda)}, Proposition \ref{chX}, Lemma \ref{3}, together with  Lemma \ref{exact-sequence} and Proposition \ref{GK-e-M}. \eqref{5} follows from \eqref{4} and the fact that $0 \le \mathsf{e}_d(N(\lambda)) \le \Theta(\lambda)$ and ${\sf e}_d(L(\lambda))\geq0$. In particular, the upper bound is attained precisely when $M_{\mathfrak{p}}(\lambda)$ is irreducible.

From \eqref{4} we have
\begin{align*}
    \Theta(\lambda) &= \sum_{k \geq 1} {\sf e}_d(M_{\mathfrak{p}}(\lambda)^k)\\&={\sf e}_d(N(\lambda))+\sum_{k \geq 2} {\sf e}_d(M_{\mathfrak{p}}(\lambda)^k).
\end{align*}
If $M_{\mathfrak{p}}(\lambda)^2=0$, we have $M_{\mathfrak{p}}(\lambda)^k=0$ for $k\geq 2$ and $\sum_{k \geq 2} {\sf e}_d(M_{\mathfrak{p}}(\lambda)^k)=0$, which means that $\Theta(\lambda)={\sf e}_d(N(\lambda))$.

Conversely, if $\Theta(\lambda)={\sf e}_d(N(\lambda))$, then $\sum_{k \geq 2} {\sf e}_d(M_{\mathfrak{p}}(\lambda)^k)=0$, which gives ${\sf e}_d(M_{\mathfrak{p}}(\lambda)^k)=0$ for every $k\geq2$. In particular, ${\sf e}_d(M_{\mathfrak{p}}(\lambda)^2)=0$. Then $\GKD M_{\mathfrak{p}}(\lambda)^2<d$. If $M_{\mathfrak{p}}(\lambda)^2\neq0$, Remark \ref{GK-homogeneous} implies $\GKD M_{\mathfrak{p}}(\lambda)^2=d$, a contradiction. Hence $M_{\mathfrak{p}}(\lambda)^2=0$.
    
\end{proof}

\begin{Cor}
    If $\Theta(\lambda) < 2^{\dim \mathfrak{u}_1^-} \dim_{\mathbb{C}} V(\lambda)$, then $\operatorname{GKdim} L(\lambda) = \dim \mathfrak{u}_0^-$. If $\Theta(\lambda) = 1$, then $M_{\mathfrak{p}}(\lambda)$ is reducible, $M_{\mathfrak{p}}(\lambda)^2 = 0$, and
\[
\mathsf{e}_d(L(\lambda)) = 2^{\dim \mathfrak{u}_1^-} \dim_{\mathbb{C}} V(\lambda) - 1.
\]
\end{Cor}
\begin{proof}
 The first assertion follows from \eqref{5} since ${\sf e}_d(L(\lambda))\geq 2^{\dim \mathfrak{u}_1^-}\dim_{\mathbb{C}} V(\lambda)-\Theta(\lambda)>0$. If $\Theta(\lambda) = 1$, then $M_{\mathfrak{p}}(\lambda)$ is reducible by Theorem \ref{theta-reducibility}. Also,
 \begin{align*}
    1&= \Theta(\lambda)\\ &= \sum_{k \geq 1} {\sf e}_d(M_{\mathfrak{p}}(\lambda)^k)\\&={\sf e}_d(N(\lambda))+\sum_{k \geq 2} {\sf e}_d(M_{\mathfrak{p}}(\lambda)^k).
 \end{align*}
Then ${\sf e}_d(N(\lambda))=1$ since $N(\lambda)\neq 0$, and $M_{\mathfrak{p}}(\lambda)^2 = 0$ by Lemma \ref{lem-theta=e}. \eqref{4} gives the value of ${\sf e}_d(L(\lambda))$.
 
\end{proof}

\begin{Exam}
  Let   $\frg=\mathfrak{osp}(3|2)$. Use the positive roots
\[
\Delta_0^+ = \{\epsilon, 2\delta\}, \qquad \Delta_1^+ = \{\delta - \epsilon, \delta, \delta + \epsilon\},
\]
where $(\epsilon, \epsilon) = 1$, $(\delta, \delta) = -1$, and $(\epsilon, \delta) = 0$. Take ${\rm I} = \{\epsilon\}$ and $\lambda = \delta$. Then $\rho = (\epsilon - \delta)/2$, $\dim\fru_0^- = 1$, $\dim\fru_1^- = 3$, and $\dim V(\lambda) = 1$. We have $\Psi_{\lambda, \mathrm{non\text{-}iso}} = \{\delta\}$, $ \Psi_{\lambda, \mathrm{iso}} = \{\alpha= \delta + \epsilon\}$ and $\mathfrak P_\fru = 1 - e^{-2\delta}$.

By Lemma \ref{Bn-chi-nu} for $\chi_\alpha^{\mathfrak{p}}(\lambda - \alpha)$, the four summands of $\mathfrak P_\fru\chi_\alpha^{\mathfrak{p}}(-\epsilon)$ are
\[
-1, \qquad -e^{-\delta}, \qquad e^{-\delta}, \qquad e^{-2\delta},
\]
corresponding to $\varnothing$, $\{\delta\}$, $\{\delta - \epsilon\}$, and $\{\delta, \delta - \epsilon\}$, respectively. Thus $\mathfrak P_\fru\chi_\alpha^{\mathfrak{p}}(-\epsilon) = -\mathfrak P_\fru$ and $\chi_\alpha^{\mathfrak{p}}(-\epsilon) = -1$. Its coefficient sum after multiplication by $\mathfrak P_\fru$ is zero. The natural simple $\mathfrak{g}$-module has highest weight $\delta$ and weights $0, \pm\delta, \pm\epsilon$, each with multiplicity one. We have
\[
\mathcal{J}_\lambda = \mathrm{ch}\, M_{\mathfrak{p}}(0) - 1, \qquad \Theta(\lambda) = 8, \qquad\operatorname{ch }L(\delta)=1 + e^\delta + e^{-\delta} + e^\epsilon + e^{-\epsilon}.
\]
The Weyl character formula gives
\[
\mathrm{ch}\, M_{\mathfrak{p}}(\delta) - \mathrm{ch}\, M_{\mathfrak{p}}(0) = e^\delta (1 + e^{-\delta+\epsilon})(1 + e^{-\delta-\epsilon})=\operatorname{ch }L(\delta)-1.
\]
Therefore 
\[
\begin{aligned}
\operatorname{ch}N(\delta)
&=\operatorname{ch}M_{\mathfrak p}(\delta)
-\operatorname{ch}L(\delta)\\
&=\operatorname{ch}M_{\mathfrak p}(0)-1\\
&=\mathcal J_{\lambda}.
\end{aligned}
\]
and $M_{\mathfrak{p}}(\delta)^2 = 0$ by Lemma \ref{3}. From Lemma \ref{exact-sequence} and the fact that $\dim L(\delta)=5$, we have 
$$(\operatorname{GKdim} L(\delta), \mathsf{e}(L(\delta))) = (0, 5),\qquad\mathsf{e}_1(N(\delta)) = 8.$$ 
\end{Exam}

\section{Divisibility of the numerical invariant}\label{section-divisibility}
\subsection{Divisibility of $I_\alpha(\lambda)$}
For  $\alpha \in \frh^*$, let $T_\alpha f(\nu) = f(\nu - \alpha)$ and define
\[
s_\alpha^{\mathfrak{l}} = \#\{\gamma \in \Delta_\frl^+ \mid (\alpha, \gamma^\vee) \neq 0\}.
\]

\begin{Lem}\label{poly}
Let $\alpha\in\mathfrak h^*$ and let $f$ be a polynomial function on $\mathfrak h^*$. Suppose that
$f(\nu+t\alpha)$ has degree at most $m$ in $t$ for every $\nu\in\mathfrak h^*$. Then
    \[
    (1-T_\alpha)^{m+1}f(\nu)=0.
    \]
\end{Lem}

\begin{proof}
Since $f(\nu+t\alpha)$ has degree at most $m$ in $t$, write
    \[
        f(\nu+t\alpha)=\sum_{k=0}^{m}a_kt^k.
    \]
By the definition of $T_\alpha$, we have
\begin{align*}
(1-T_\alpha)f(\nu+t\alpha)&=f(\nu+t\alpha)-f(\nu+(t-1)\alpha)\\&=\sum_{k=0}^{m}a_k\big(t^k-(t-1)^k\big).
    \end{align*}
Thus the operator $1-T_\alpha$ lowers the polynomial degree along the $\alpha$-direction by at least one. Repeating this process, we obtain
    \[
        (1-T_\alpha)^{m+1}f(\nu+t\alpha)=0.
    \]
    Taking $t=0$ gives the desired assertion.
\end{proof}

\begin{Prop}\label{divide}
 For $\alpha \in \overline{\Delta}_1^+$ and $\lambda\in P(\Delta_\frl)$,  one has $s_\alpha^{\mathfrak{l}} \le \dim\fru_1^- - 1$ and
\begin{equation}\label{I(lambda)}
I_\alpha(\lambda) = \sum_{j=0}^{s_\alpha^{\mathfrak{l}}} 2^{\dim\fru_1^--1-j} (1 - T_\alpha)^j \mathcal{D}_{\mathfrak{l}}(\lambda - \alpha).
\end{equation}
In particular, $2^{\dim\fru_1^--1-s_\alpha^{\mathfrak{l}}}$ divides $I_\alpha(\lambda)$, written $2^{\dim\fru_1^--1-s_\alpha^{\mathfrak{l}}}\mid I_\alpha(\lambda)$.
\end{Prop}
\begin{proof}
For $\gamma\in\Delta_\frl^+$ with $(\alpha, \gamma^\vee) \neq 0$, we have $\alpha\neq s_\gamma\alpha\in\Delta_1^+$. Next we prove that
\[
\begin{aligned}
\left\{\gamma\in\Delta_{\mathfrak l}^{+}
\mid(\alpha,\gamma^\vee)\neq0\right\}
&\overset{\theta}{\longrightarrow}
\Delta_{1}^{+}\setminus\{\alpha\},\\
\gamma&\longmapsto s_\gamma\alpha
\end{aligned}
\]
is injective. Let $\gamma_1\neq\gamma_2\in\Delta_{\mathfrak l}^{+}$ such that $(\alpha,\gamma_1^\vee)\neq0$ and $(\alpha,\gamma_2^\vee)\neq0$. Suppose that $s_{\gamma_1}\alpha=s_{\gamma_2}\alpha$. Then
\[
\gamma_1=\frac{(\alpha,\gamma_2^\vee)}{(\alpha,\gamma_1^\vee)}\gamma_2.
\]
We must have $\gamma_1=\gamma_2$ since $\gamma_1$, $\gamma_2$ are positive and $\Delta_\frl$ is a reduced root system. Hence
\[
\begin{aligned}
s_\alpha^{\mathfrak l}
&=\#\{\gamma\in\Delta_{\mathfrak l}^{+}
\mid(\alpha,\gamma^\vee)\neq0\}\\
&\leq|\Delta_{1}^{+}\setminus\{\alpha\}|\\
&=\dim\fru_1^--1.
\end{aligned}
\]

For the latter assertion, we have
\begin{align*}
\mathcal C_{\mathfrak{l}}(\nu) \prod_{\beta \in \Delta_{1}^+} (1 + e^{-\beta})=\sum_{{\rm J} \subseteq \Delta_{1}^+}\mathcal C_{\mathfrak{l}}(\nu - \beta_{\rm J})
\end{align*}
by Lemma \ref{Bn-chi-nu}, which means that 
\[
\sum_{\rm J \subseteq \Delta_{1}^+} \mathcal D_{\mathfrak{l}}(\nu - \beta_{\rm J}) = 2^{\dim \fru_1^-} \mathcal D_{\mathfrak{l}}(\nu)
\]
by Proposition \ref{coff}. Let $\nu=\lambda-\alpha$ and separate the subsets of $\Delta_{1}^+$ according to whether they contain $\alpha$, we obtain
\begin{equation}
\begin{aligned}\label{I+I}
    2^{\dim \fru_1^-}\mathcal D_{\mathfrak l}(\lambda-\alpha)&=\sum_{\rm J \subseteq \Delta_{1}^+} \mathcal D_{\mathfrak{l}}(\lambda-\alpha - \beta_{\rm J})
    \\&=\sum_{\rm J\subseteq
    \Delta_{1}^+\setminus\{\alpha\}}\mathcal D_{\mathfrak l}(\lambda-\alpha-\beta_{\rm J})+
    \sum_{\rm J\subseteq\Delta_{1}^+\setminus\{\alpha\}}\mathcal D_{\mathfrak l}(\lambda-2\alpha-\beta_{\rm J})\\
    &=I_\alpha(\lambda)+I_\alpha(\lambda-\alpha)\\
    &=(1+T_\alpha)I_\alpha(\lambda),
\end{aligned}
\end{equation}
We regard  $I_\alpha $ and  $\mathcal{D}_{\mathfrak{l}} $ as polynomials on  $\mathfrak{h}^* $ via their defining formulas. By definition, each summand of $I_\alpha(\lambda + t\alpha)$ is a Weyl dimension polynomial in $t$ of degree at most $s_\alpha^{\mathfrak{l}}$, because the only factors depending on $t$ are indexed by roots $\gamma$ with $(\alpha,\gamma^\vee) \neq 0$. Hence Lemma\ref{poly} gives $(1 - T_\alpha)^{s_\alpha^{\mathfrak{l}}+1}I_\alpha = 0$. It follows that
\[
\begin{aligned}
\sum_{j=0}^{s_\alpha^{\mathfrak l}}2^{{\dim \fru_1^-}-1-j}&(1-T_\alpha)^j \mathcal D_{\mathfrak l}(\lambda-\alpha)\\&=
\sum_{j=0}^{s_\alpha^{\mathfrak l}}\frac{1}{2^{j+1}}(1-T_\alpha)^j(1+T_\alpha)I_\alpha(\lambda)\\&=\sum_{j=0}^{s_\alpha^{\mathfrak l}}\frac{1}{2^{j+1}}(1-T_\alpha)^j\big(2-(1-T_\alpha)\big)I_\alpha(\lambda)\\&=\sum_{j=0}^{s_\alpha^{\mathfrak l}}
\frac{(1-T_\alpha)^j}{2^j}I_\alpha(\lambda)-\sum_{j=0}^{s_\alpha^{\mathfrak l}}
\frac{(1-T_\alpha)^{j+1}}{2^{j+1}}I_\alpha(\lambda)\\&=I_\alpha(\lambda)-
\frac{(1-T_\alpha)^{s_\alpha^{\mathfrak l}+1}}{2^{s_\alpha^{\mathfrak l}+1}}I_\alpha(\lambda)\\&=I_\alpha(\lambda). 
\end{aligned}
\]

By \eqref{I(lambda)} we have
\begin{align*}
    I_\alpha(\lambda) &= \sum_{j=0}^{s_\alpha^{\mathfrak{l}}} 2^{\dim\fru_1^--1-j} (1 - T_\alpha)^j \mathcal{D}_{\mathfrak{l}}(\lambda - \alpha)\\&=2^{\dim\fru_1^--1-s_\alpha^{\mathfrak{l}}}  \sum_{j=0}^{s_\alpha^{\mathfrak{l}}} 2^{s_\alpha^{\mathfrak{l}}-j} (1 - T_\alpha)^j\mathcal D_{\mathfrak{l}}(\lambda - \alpha).
\end{align*}
Next we will show that $\sum_{j=0}^{s_\alpha^{\mathfrak{l}}} 2^{s_\alpha^{\mathfrak{l}}-j} (1 - T_\alpha)^j \mathcal D_{\mathfrak{l}}(\lambda - \alpha)\in\Z$. Proposition \ref{coff} shows that if $\nu\in P(\Delta_\frl)$, then $\mathcal D_{\mathfrak l}(\nu)\in\Z$. Since $\lambda\in P(\Delta_\frl)$ and $(\alpha,\gamma^\vee) \in \mathbb{Z}$ for every $\gamma \in \mathrm{I}$, we have $\lambda-(k+1)\alpha\in P(\Delta_\frl)$ for $k\in\Z_{\geq 0}$. Then $\mathcal D_{\mathfrak l}(\lambda-(k+1)\alpha)\in\Z$.

The binomial theorem gives
\[
\begin{aligned}
(1-T_\alpha)^j\mathcal D_{\mathfrak l}(\lambda-\alpha)=\sum_{k=0}^j(-1)^k\binom jk\mathcal D_{\mathfrak l}(\lambda-(k+1)\alpha)\in\mathbb Z,
\end{aligned}
\]
which shows that $2^{\dim\fru_1^--1-s_\alpha^{\mathfrak{l}}}\mid I_\alpha(\lambda)$.

\end{proof}

\begin{Cor}
    If $\Psi_{\lambda,\mathrm{iso}}^i = \varnothing$, then $2^{\dim\fru_1^-}\mid\Theta_i(\lambda)$. Otherwise, put $s_i = \max_{\alpha \in \Psi_{\lambda,\mathrm{iso}}^i} s_\alpha^{\mathfrak{l}}$. Then $2^{\dim\fru_1^--1-s_i}\mid\Theta_i(\lambda)$. For $\dim\fru_1^- > 0$, if $\Theta(\lambda) = 1$, there exists $\alpha\in\Psi_{\lambda,\mathrm{iso}}$  such that $s_\alpha^{\mathfrak{l}} = \dim\fru_1^- - 1$.
\end{Cor}
\begin{proof}
If $\Psi_{\lambda,\mathrm{iso}}^i = \varnothing$, by \eqref{constant} we have

    $$\Theta_i(\lambda) = 2^{\dim \fru_1^-} \sum_{\alpha \in \Psi_{\lambda, \text{non-iso}}^i} \mathcal{D}_{\mathfrak{l}}(s_\alpha \cdot \lambda).$$
    Then $2^{\dim\fru_1^-}\mid\Theta_i(\lambda)$ since $\mathcal{D}_{\mathfrak{l}}(s_\alpha \cdot \lambda)\in\Z$ by Proposition \ref{coff}. Now suppose $\Psi_{\lambda,\mathrm{iso}}^i \neq \varnothing$ and take $\alpha \in \Psi_{\lambda, \text{iso}}^i$. By the definition of $s_i$, we have $2^{\dim \fru_1^--1-s_i}\mid I_\alpha(\lambda)$ by Proposition \ref{divide} since $\dim\fru_1^--1-s_i\leq \dim\fru_1^--1-s_\alpha^\frl$. It then follows that $2^{\dim\fru_1^--1-s_i}\mid\Theta_i(\lambda)$ because $\dim\fru_1^--1-s_i\leq \dim\fru_1^-$.

    If $\Theta(\lambda) = 1$, then there exists $i_0$ such that $\Theta_{i_0}(\lambda)=1$ and $\Theta_{i}(\lambda)=0$ for every $i\neq i_0$ by Theorem \ref{theta-reducibility}. If $\Psi_{\lambda,\mathrm{iso}}^{i_0}=\varnothing$, we have $2^{\dim\fru_1^-}\mid1$, a contradiction since $\dim\fru_1^->0$. Thus $\Psi_{\lambda,\mathrm{iso}}^{i_0}\neq\varnothing$ and $2^{\dim\fru_1^--1-s_{i_0}}\mid1$. It gives $s_{i_0}=\dim\fru_1^--1$. Then there must exist $\alpha\in\Psi_{\lambda,\mathrm{iso}}^{i_0}$ such that $s_\alpha^{\mathfrak{l}} = \dim\fru_1^- - 1$.

\end{proof}

\subsection{The optimal common divisor}
Denote by ${\sf gcd}$ the greatest common divisor. Set
\begin{align*}
    g_\alpha &= \underset{\substack{\lambda \in P^+(\Delta_{\mathfrak{l}}) \\ \sum_{\gamma \in {\rm I}}(\lambda,\gamma^\vee) \le |\Delta_{\mathfrak{l}}^+|}}{{\sf gcd}} I_\alpha(\lambda),\\G_i &= {\sf gcd}\left(\{2^{\dim \mathfrak{u}_1^-}\} \cup \{g_\alpha \mid \alpha \in \overline{\Delta}_1^+ \cap \Delta^i\}\right)=\begin{cases}
\mathop{\sf gcd}\limits_{\alpha \in \overline{\Delta}_1^+ \cap \Delta^i} g_\alpha, & \overline{\Delta}_1^+ \cap \Delta^i \neq \varnothing, \\
2^{\dim \mathfrak{u}_1^-}, & \overline{\Delta}_1^+ \cap \Delta^i = \varnothing.
\end{cases},\\G&=\mathop{\mathsf{gcd}}\limits_{1\leq i\leq n}G_i,\\\mathcal S_i&=\left\{
\lambda\in P^+(\Delta_{\mathfrak l})\mid
\begin{array}{l}
|\Psi_\lambda|=1,\Psi_\lambda=\Psi_\lambda^i,N(\lambda)\text{ is simple},M_{\mathfrak p}(\lambda)^2=0
\end{array}
\right\}.
\end{align*}

\begin{Lem}\label{lem:optimal-divisor}
    For $\alpha\in\overline{\Delta}_1^+$, we have
    \begin{enumerate}
        \item ${\sf gcd}_{\lambda\in P(\Delta_{\mathfrak{l}})}I_\alpha(\lambda)={\sf gcd}_{\lambda\in P^+(\Delta_{\mathfrak{l}})}I_\alpha(\lambda)=g_\alpha$.

        \item $2^{\dim\mathfrak{u}_1^--1-s_\alpha^{\mathfrak{l}}}\mid g_\alpha\mid 2^{\dim\mathfrak{u}_1^-}$.

        \item $ g_{w\alpha}=g_\alpha$ for every $w\in W_{\mathfrak{l}}$.

        \item For every $\nu\in P(\Delta_{\mathfrak{l}})$,
        one has
        \[
            \mathop{\sf gcd}_{\substack{
                \lambda\in P^+(\Delta_{\mathfrak{l}})\\
                \sum_{\gamma\in {\rm I}}(\lambda,\gamma^\vee)
                \leq|\Delta_{\mathfrak{l}}^+|
            }}
            I_\alpha(\lambda+\nu)
            =g_\alpha.
        \]
    \end{enumerate}
\end{Lem}

\begin{proof}
\begin{enumerate}
    \item 
 Recall that
\[
\mathcal D_{\mathfrak{l}}(\lambda) =\prod_{\gamma\in\Delta_{\mathfrak{l}}^+}\frac{(\lambda+\rho,\gamma^\vee)}
{(\rho_{\mathfrak{l}},\gamma^\vee)},\qquad I_\alpha(\lambda)=\sum_{{\rm J}\subseteq\Delta_1^+\setminus\{\alpha\}}\mathcal D_{\mathfrak{l}}(\lambda-\alpha-\beta_{\rm J}).
    \]
Hence $I_\alpha(\lambda)$ is a polynomial in the variables $(\lambda,\gamma^\vee)$, $\gamma\in {\rm I}$,
 of total degree at most $|\Delta_{\mathfrak{l}}^+|$. Moreover, since $ \lambda-\alpha-\beta_{\rm J}
\in P(\Delta_{\mathfrak{l}})$ for every $\lambda\in P(\Delta_{\mathfrak{l}})$, Proposition \ref{coff} implies that $I_\alpha(\lambda)\in\mathbb{Z}$.

For each $\gamma\in {\rm I}$, choose a fundamental weight $\omega_\gamma$ of $\mathfrak{l}$ satisfying
    \[
        (\omega_\gamma,\eta^\vee)=\delta_{\gamma,\eta},\qquad \eta\in {\rm I}.
    \]
    Define the difference operator $\nabla_\gamma$
    by
    \[
        \nabla_\gamma f(\lambda)=f(\lambda+\omega_\gamma)-f(\lambda).
    \]
    By the multivariate Newton interpolation formula, we have
    \begin{equation}\label{eq:newton-interpolation}
        I_\alpha(\lambda)
        =
        \sum_{\substack{
            k_\gamma\in\mathbb{Z}_{\geq0},\ \gamma\in {\rm I}\\
            \sum_{\gamma\in {\rm I}}k_\gamma
            \leq|\Delta_{\mathfrak{l}}^+|
        }}
        \left(
            \prod_{\gamma\in {\rm I}}\nabla_\gamma^{k_\gamma}
            I_\alpha
        \right)(0)
        \prod_{\gamma\in {\rm I}}
        \binom{(\lambda,\gamma^\vee)}{k_\gamma}.
    \end{equation}
    Indeed, the products
    \[
        \prod_{\gamma\in {\rm I}}
        \binom{(\lambda,\gamma^\vee)}{k_\gamma},
        \qquad
        \sum_{\gamma\in {\rm I}}k_\gamma
        \leq|\Delta_{\mathfrak{l}}^+|,
    \]
form a basis of the space of polynomials in $(\lambda,\gamma^\vee)$, $\gamma\in {\rm I}$, of total
degree at most $|\Delta_{\mathfrak{l}}^+|$. The coefficients in \eqref{eq:newton-interpolation} are obtained by applying the corresponding difference operators and taking $\lambda=0$.

By the binomial theorem, we have
    \begin{align*}
        &\left(
            \prod_{\gamma\in {\rm I}}\nabla_\gamma^{k_\gamma}
            I_\alpha
        \right)(0)\\
        &\quad=
        \sum_{\substack{
            0\leq j_\gamma\leq k_\gamma\\
            \gamma\in {\rm I}
        }}
        (-1)^{\sum_{\gamma\in {\rm I}}(k_\gamma-j_\gamma)}
        \left(
            \prod_{\gamma\in {\rm I}}
            \binom{k_\gamma}{j_\gamma}
        \right)
        I_\alpha\left(
            \sum_{\gamma\in {\rm I}}j_\gamma\omega_\gamma
        \right).
    \end{align*}
    Observe that
    \[
        \sum_{\gamma\in {\rm I}}j_\gamma\omega_\gamma
        \in P^+(\Delta_{\mathfrak{l}}),\qquad \sum_{\gamma\in {\rm I}}j_\gamma
        \leq
        \sum_{\gamma\in {\rm I}}k_\gamma
        \leq|\Delta_{\mathfrak{l}}^+|.
    \]
    It follows from the definition of $g_\alpha$ that
    \[
        g_\alpha\mid
        \left(
            \prod_{\gamma\in {\rm I}}\nabla_\gamma^{k_\gamma}
            I_\alpha
        \right)(0).
    \]
Since $\binom{(\lambda,\gamma^\vee)}{k_\gamma}\in\mathbb{Z}$ for every $\lambda\in P(\Delta_{\mathfrak{l}})$, \eqref{eq:newton-interpolation} gives
    \[
        g_\alpha\mid I_\alpha(\lambda),
        \qquad
        \lambda\in P(\Delta_{\mathfrak{l}}).
    \]
    Consequently,
    \[
        g_\alpha\mid
        \mathop{{\sf gcd}}_{\lambda\in P(\Delta_{\mathfrak{l}})}
        I_\alpha(\lambda).
    \]
    The reverse divisibility follows immediately from the definition of $g_\alpha$. Thus
    \[
        \mathop{{\sf gcd}}_{\lambda\in P(\Delta_{\mathfrak{l}})}
        I_\alpha(\lambda)=g_\alpha.
    \]
    Since
    \begin{align*}
        \left\{
            \lambda\in P^+(\Delta_{\mathfrak{l}})
            \ \middle|\
            \sum_{\gamma\in I}(\lambda,\gamma^\vee)
            \leq|\Delta_{\mathfrak{l}}^+|
        \right\}
        \subseteq P^+(\Delta_{\mathfrak{l}})
        \subseteq P(\Delta_{\mathfrak{l}}),
    \end{align*}
    we also obtain
    \[
        \mathop{{\sf gcd}}_{\lambda\in P^+(\Delta_{\mathfrak{l}})}
        I_\alpha(\lambda)=g_\alpha.
    \]

    \item By Proposition \ref{divide}, one has $2^{\dim\mathfrak{u}_1^--1-s_\alpha^{\mathfrak{l}}}
        \mid I_\alpha(\lambda)$ for every $\lambda\in P^+(\Delta_{\mathfrak{l}})$. Hence assertion (1) implies that $2^{\dim\mathfrak{u}_1^--1-s_\alpha^{\mathfrak{l}}}\mid g_\alpha$.
    
On the other hand, by \eqref{I+I} we obtain
    \begin{align*}
        I_\alpha(\lambda)+I_\alpha(\lambda-\alpha)=2^{\dim\mathfrak{u}_1^-}\mathcal D_{\mathfrak{l}}(\lambda-\alpha).
    \end{align*}
  Taking $\lambda=\alpha$ and noting that $\mathcal D_{\mathfrak{l}}(0)=1$, we obtain $ I_\alpha(\alpha)+I_\alpha(0)=2^{\dim\mathfrak{u}_1^-}$. Since $\alpha,0\in P(\Delta_{\mathfrak{l}})$,
    assertion (1) gives
    \[
        g_\alpha\mid I_\alpha(\alpha),
        \qquad
        g_\alpha\mid I_\alpha(0).
    \]
    Therefore we have  $g_\alpha\mid 2^{\dim\mathfrak{u}_1^-}$.

\item Recall that the Weyl dimension formula satisfies
    \[
       \mathcal D_{\mathfrak{l}}(w\cdot\lambda)=\operatorname{sign}(w) \mathcal D_{\mathfrak{l}}(\lambda),\qquad w\in W_{\mathfrak{l}}.
    \]
 Thus
    \begin{align*}
        I_{w\alpha}(w\cdot\lambda)&=\sum_{{\rm J}\subseteq\Delta_1^+\setminus\{w\alpha\}}
       \mathcal D_{\mathfrak{l}}(w\cdot\lambda-w\alpha-\beta_{\rm J})\\&=\sum_{{\rm J}\subseteq\Delta_1^+\setminus\{\alpha\}}\mathcal D_{\mathfrak{l}}(w\cdot\lambda-w\alpha-w\beta_{\rm J})\\&=\sum_{{\rm J}\subseteq\Delta_1^+\setminus\{\alpha\}}\mathcal D_{\mathfrak{l}}
        \bigl(w\cdot(\lambda-\alpha-\beta_{\rm J})\bigr)\\&=\operatorname{sign}(w)
        \sum_{{\rm J}\subseteq\Delta_1^+\setminus\{\alpha\}}\mathcal D_{\mathfrak{l}}(\lambda-\alpha-\beta_{\rm J})\\&=\operatorname{sign}(w)I_\alpha(\lambda).
    \end{align*}
    Moreover, the dot action of $W_{\mathfrak{l}}$
    preserves $P(\Delta_{\mathfrak{l}})$.
    By assertion (1), we have
    \begin{align*}
        g_{w\alpha}
        &=
        {\sf gcd}_{\lambda\in P(\Delta_{\mathfrak{l}})}
        I_{w\alpha}(\lambda)\\
        &=
        {\sf gcd}_{\lambda\in P(\Delta_{\mathfrak{l}})}
        I_{w\alpha}(w\cdot\lambda)\\
        &=
        {\sf gcd}_{\lambda\in P(\Delta_{\mathfrak{l}})}
        \operatorname{sign}(w)I_\alpha(\lambda)\\
        &=
        {\sf gcd}_{\lambda\in P(\Delta_{\mathfrak{l}})}
        I_\alpha(\lambda)
        =g_\alpha.
    \end{align*}

    \item Fix $\nu\in P(\Delta_{\mathfrak{l}})$.
    Since $I_\alpha(\lambda+\nu)$ is an integer-valued
    polynomial in $(\lambda,\gamma^\vee)$, $\gamma\in {\rm I}$,
    of total degree at most $|\Delta_{\mathfrak{l}}^+|$,
    the argument in assertion (1) applies equally to
    $I_\alpha(\lambda+\nu)$. Hence
    \[
        \mathop{{\sf gcd}}_{\substack{
            \lambda\in P^+(\Delta_{\mathfrak{l}})\\
            \sum_{\gamma\in {\rm I}}(\lambda,\gamma^\vee)
            \leq|\Delta_{\mathfrak{l}}^+|
        }}
        I_\alpha(\lambda+\nu)
        =
        \mathop{{\sf gcd}}_{\lambda\in P(\Delta_{\mathfrak{l}})}
        I_\alpha(\lambda+\nu).
    \]
    Since $P(\Delta_{\mathfrak{l}})+\nu  =P(\Delta_{\mathfrak{l}})$, assertion (1) gives
    \[
        \mathop{{\sf gcd}}_{\lambda\in P(\Delta_{\mathfrak{l}})}
        I_\alpha(\lambda+\nu)
        =
        \mathop{{\sf gcd}}_{\lambda\in P(\Delta_{\mathfrak{l}})}
        I_\alpha(\lambda)
        =g_\alpha.
    \]

    \end{enumerate}
\end{proof}

\begin{Thm}\label{thm-divilibity}
For every $1\leq i\leq n$, the set $\mathcal{S}_i\neq\varnothing$, and
\[
\mathop{{\sf gcd}}\limits_{\lambda\in P^+(\Delta_{\mathfrak{l}})}\Theta_i(\lambda)=\mathop{{\sf gcd}}\limits_{\lambda\in\mathcal{S}_i}
\Theta(\lambda)=\mathop{{\sf gcd}}\limits_{\lambda\in\mathcal{S}_i}{\sf e}_d(N(\lambda))=G_i.
    \]
If $\overline{\Delta}_1^+\cap\Delta^i \neq\varnothing$, then $\mathop{{\sf gcd}}\limits_{\lambda\in\mathcal{S}_i}{\sf e}_d(L(\lambda))=G_i$.  Consequently, if \(n > 0\), then \(\mathop{{\sf gcd}}\limits_{\lambda \in P^+(\Delta_{\mathfrak{l}})} \Theta(\lambda) = G\).
\end{Thm}

\subsection{An isolated root case}
Fix $\alpha \in \overline{\Delta}_1^+$ and put $s = s_\alpha^{\mathfrak{l}}$. Choose the $\Delta_\frl$-dominant root $\alpha_0 \in W_{\mathfrak{l}}\alpha$, so that $(\alpha_0,\gamma^\vee) \ge 0 \text{ for all } \gamma \in \mathrm{I}$. Put
\[
m_\alpha = s! \prod_{\substack{\gamma \in \Delta_{\mathfrak{l}}^+ \\ (\alpha_0, \gamma^\vee) \neq 0}} \frac{(\alpha_0, \gamma^\vee)}{(\rho_{\mathfrak{l}}, \gamma^\vee)}.
\]

\begin{Prop}
    $m_\alpha\in\Z_{\geq0}$ and 
    \[
g_\alpha = 2^{\dim\fru_1^--1-s} \iff m_\alpha \text{ is odd.}
\]
Furthermore, if $\overline{\Delta}_1^+\cap\Delta^i\neq\varnothing$, put $ s_i^*=
\max\limits_{\alpha\in\overline{\Delta}_1^+\cap\Delta^i}s_\alpha^{\mathfrak{l}}$. Then $G_i= 2^{\dim\mathfrak{u}_1^--1-s_i^*}$ if and only if there exists  $\alpha\in\overline{\Delta}_1^+\cap\Delta^i$ such that
    \[
        s_\alpha^{\mathfrak{l}}=s_i^*
        \qquad\text{and}\qquad
        m_\alpha\equiv1\pmod{2}.
    \]
\end{Prop}
\begin{proof}
    By Lemma \ref{lem:optimal-divisor}, we have $g_{w\alpha}=g_\alpha$ for $w\in W_\frl$. Let $\alpha_0\in W_\frl\alpha$ such that $(\alpha_0,\gamma^\vee)\geq0$ with $\gamma\in {\rm I}$ and $g_{\alpha_0}=g_\alpha$. Then we have
    \[
\begin{aligned}
s_{\alpha_0}^{\mathfrak l}=s_{w\alpha}^{\mathfrak l}&=\#\{\gamma\in\Delta_{\mathfrak l}^+
\mid(w\alpha,\gamma^\vee)\neq0\}\\&=\frac12\#\{\gamma\in\Delta_{\mathfrak l}\mid(w\alpha,\gamma^\vee)\neq0\}\\&=\frac12\#\{\gamma\in\Delta_{\mathfrak l}
\mid(\alpha,w^{-1}\gamma^\vee)\neq0\}\\&=\frac12\#\{\gamma\in\Delta_{\mathfrak l}\mid(\alpha,\gamma^\vee)\neq0\}\\&=s_\alpha^{\mathfrak l}.
\end{aligned}
\]

Since $\alpha_0$ is $\Delta_\frl$-dominant, we have $(\alpha_0,\gamma^\vee)\geq0$ for $\gamma\in {\rm I}$. Let
    \[
     {\rm I}_0=\left\{\gamma\in {\rm I}\mid(\alpha_0,\gamma^\vee)=0\right\},
    \]
and let $\mathfrak{l}_0$ be the standard Levi subalgebra of $\mathfrak{l}$ corresponding to $I_0$. We claim that
    \begin{equation}\label{eq:orthogonal-levi-roots}
        \Delta_{\mathfrak{l}_0}^+=\left\{ \gamma\in\Delta_{\mathfrak{l}}^+\mid(\alpha_0,\gamma^\vee)=0
        \right\}.
    \end{equation}
Indeed, for every $\gamma\in\Delta_{\mathfrak{l}}^+$, write $\gamma^\vee=\sum_{\eta\in {\rm I}}c_\eta\eta^\vee$ for $c_\eta\in\mathbb{Z}_{\geq0}$. Then
\[
(\alpha_0,\gamma^\vee) =\sum_{\eta\in {\rm I}}c_\eta(\alpha_0,\eta^\vee).
\]
Since each summand on the right-hand side is non-negative, we have $(\alpha_0,\gamma^\vee)=0$ if and only if $c_\eta=0$ for every $\eta\in {\rm I}\setminus {\rm I}_0$. This is equivalent to $\gamma\in\Delta_{\mathfrak{l}_0}^+$, proving \eqref{eq:orthogonal-levi-roots}.

Let $\rho_{\mathfrak{l}_0}$ be the Weyl vector of $\Delta_{\mathfrak{l}_0}^+$. Since $(\rho,\eta^\vee)
=(\rho_{\mathfrak{l}},\eta^\vee)=(\rho_{\mathfrak{l}_0},\eta^\vee)=1$ for every $\eta\in {\rm I}_0$, it follows that
    \[
    (\rho,\gamma^\vee)=(\rho_{\mathfrak{l}},\gamma^\vee)=(\rho_{\mathfrak{l}_0},\gamma^\vee)
    \]
    for every $\gamma\in\Delta_{\mathfrak{l}_0}^+$. Consequently,
\begin{equation}\label{eq:levi-subsystem-dimension}
\begin{aligned}
\mathcal D_{\mathfrak{l}_0}(\lambda)=\prod_{\gamma\in\Delta_{\mathfrak{l}_0}^+}\frac{(\lambda+\rho_{\mathfrak{l}_0},
\gamma^\vee)}{(\rho_{\mathfrak{l}_0},\gamma^\vee)}=\prod_{\substack{\gamma\in\Delta_{\mathfrak{l}}^+\\
(\alpha_0,\gamma^\vee)=0}}\frac{(\lambda+\rho,\gamma^\vee)}{(\rho_{\mathfrak{l}},\gamma^\vee)}.
\end{aligned}
\end{equation}

Note that $P(\Delta_{\mathfrak{l}})\subseteq P(\Delta_{\mathfrak{l}_0})$. Applying the argument of Proposition \ref{coff} to $\mathfrak{l}_0$, we obtain $\mathcal D_{\mathfrak{l}_0}(\lambda)\in\mathbb{Z}$ for $\lambda\in P(\Delta_{\mathfrak{l}})$. In particular,
    \begin{equation}\label{eq:levi-subsystem-zero}
   \mathcal D_{\mathfrak{l}_0}(0)=1.
    \end{equation}
Now consider the polynomial $\mathcal D_{\mathfrak{l}}(\lambda+t\alpha_0)$ in $t$. By \eqref{eq:levi-subsystem-dimension}, we have
    \begin{align*}
\mathcal D_{\mathfrak{l}}(\lambda+&t\alpha_0)\\&=\prod_{\gamma\in\Delta_{\mathfrak{l}}^+}\frac{
(\lambda+\rho,\gamma^\vee)+t(\alpha_0,\gamma^\vee)}{(\rho_{\mathfrak{l}},\gamma^\vee)
}\\&=\mathcal D_{\mathfrak{l}_0}(\lambda)\prod_{\substack{\gamma\in\Delta_{\mathfrak{l}}^+\\(\alpha_0,\gamma^\vee)\neq0}}\frac{ (\lambda+\rho,\gamma^\vee)+t(\alpha_0,\gamma^\vee)
}{(\rho_{\mathfrak{l}},\gamma^\vee) }.
    \end{align*}
It means that $\mathcal D_{\mathfrak{l}}(\lambda+t\alpha_0)$ has degree at most $s_\alpha^{\mathfrak{l}}$ in $t$.
For a polynomial in $t$, let $[t^k]$ denote the coefficient of $t^k$. Taking the coefficient of $t^{s_\alpha^{\mathfrak{l}}}$ in the above identity gives
\begin{align*}
[t^{s_\alpha^{\mathfrak{l}}}]\mathcal D_{\mathfrak{l}}(\lambda+t\alpha_0)=\mathcal D_{\mathfrak{l}_0}(\lambda)
\prod_{\substack{\gamma\in\Delta_{\mathfrak{l}}^+\\(\alpha_0,\gamma^\vee)\neq0}}
\frac{(\alpha_0,\gamma^\vee)}{(\rho_{\mathfrak{l}},\gamma^\vee)}.
\end{align*}
The product here runs over precisely the roots $\gamma \in \Delta_{\mathfrak{l}}^+$ with $(\alpha_0, \gamma^\vee) \neq 0$. The remaining factors give $\mathcal D_{\mathfrak{l}_0}(\lambda)$. It follows from the definition of $m_\alpha$ that
\begin{equation}\label{eq:highest-coefficient}
(s_\alpha^{\mathfrak{l}})![t^{s_\alpha^{\mathfrak{l}}}]\mathcal D_{\mathfrak{l}}(\lambda+t\alpha_0) =
m_\alpha\mathcal D_{\mathfrak{l}_0}(\lambda).
\end{equation}
Applying the identity  $(1 - T)^s f(t) = s![t^s]f(t) $ for  $\deg f \le s $ and  $Tf(t) = f(t - 1) $ to the polynomial  $\mathcal{D}_{\mathfrak{l}}(\lambda + t\alpha_0) $, and evaluating at  $t = -1 $ using \eqref{eq:highest-coefficient}, we obtain
\begin{equation}\label{eq:highest-difference-identity}
\begin{aligned}
(1-T_{\alpha_0})^{s_\alpha^{\mathfrak{l}}}&\mathcal D_{\mathfrak{l}}(\lambda-\alpha_0)\\&=
\sum_{j=0}^{s_\alpha^{\mathfrak{l}}}(-1)^j\binom{s_\alpha^{\mathfrak{l}}}{j}\mathcal D_{\mathfrak{l}}(\lambda-(j+1)\alpha_0)\\&=(s_\alpha^{\mathfrak{l}})![t^{s_\alpha^{\mathfrak{l}}}]
\mathcal D_{\mathfrak{l}}(\lambda+t\alpha_0)\\&=m_\alpha\mathcal D_{\mathfrak{l}_0}(\lambda).
\end{aligned}
\end{equation}

 Taking $\lambda=0$ in
    \eqref{eq:highest-difference-identity}
    and using \eqref{eq:levi-subsystem-zero}, we obtain
    \begin{align*}
        m_\alpha
        &=
        (1-T_{\alpha_0})^{s_\alpha^{\mathfrak{l}}}
        \mathcal D_{\mathfrak{l}}(-\alpha_0)\\
        &=
        \sum_{j=0}^{s_\alpha^{\mathfrak{l}}}
        (-1)^j
        \binom{s_\alpha^{\mathfrak{l}}}{j}
        \mathcal D_{\mathfrak{l}}(-(j+1)\alpha_0).
    \end{align*}
Since $-(j+1)\alpha_0\in P(\Delta_{\mathfrak{l}})$, Proposition \ref{coff} implies that each summand
on the right-hand side is an integer. Hence $ m_\alpha\in\mathbb{Z}$. Also, since $\alpha_0$ is $\Delta_\frl$-dominant, we have $(\alpha_0,\gamma^\vee)>0$ for every $\gamma\in\Delta_{\mathfrak{l}}^+$ satisfying $(\alpha_0,\gamma^\vee)\neq0$. Together with
$(\rho_{\mathfrak{l}},\gamma^\vee)>0$ for $ \gamma\in\Delta_{\mathfrak{l}}^+$,  the definition of $m_\alpha$ gives $m_\alpha>0$. Therefore, $ m_\alpha\in\mathbb{Z}_{>0}$.
    
By \eqref{I(lambda)}, we have
\begin{align*}
I_{\alpha_0}(\lambda)&=\sum_{j=0}^{s_\alpha^{\mathfrak{l}}}2^{\dim\mathfrak{u}_1^--1-j}
(1-T_{\alpha_0})^j\mathcal D_{\mathfrak{l}}(\lambda-\alpha_0).
\end{align*}
Dividing both sides by
$2^{\dim\mathfrak{u}_1^--1-s_\alpha^{\mathfrak{l}}}$, we obtain
\begin{equation}\label{eq:normalized-isotropic-term}
\begin{aligned}
\frac{I_{\alpha_0}(\lambda)}{2^{\dim\mathfrak{u}_1^--1-s_\alpha^{\mathfrak{l}}}}=
\sum_{j=0}^{s_\alpha^{\mathfrak{l}}}2^{s_\alpha^{\mathfrak{l}}-j}(1-T_{\alpha_0})^j
\mathcal D_{\mathfrak{l}}(\lambda-\alpha_0).
\end{aligned}
\end{equation}
For every $j<s_\alpha^{\mathfrak{l}}$, we have $2\mid 2^{s_\alpha^{\mathfrak{l}}-j}$. Moreover, since $\mathcal D_{\mathfrak{l}}$ takes integer values on $P(\Delta_{\mathfrak{l}})$,  $(1-T_{\alpha_0})^j
\mathcal D_{\mathfrak{l}}(\lambda-\alpha_0)$ is an integer for every $\lambda\in P(\Delta_{\mathfrak{l}})$.
Thus, reducing \eqref{eq:normalized-isotropic-term} modulo $2$ and using
\eqref{eq:highest-difference-identity}, we obtain
\begin{equation}\label{eq:parity-congruence}
\begin{aligned}
\frac{I_{\alpha_0}(\lambda)}{2^{\dim\mathfrak{u}_1^--1-s_\alpha^{\mathfrak{l}}}}\equiv(1-T_{\alpha_0})^{s_\alpha^{\mathfrak{l}}}\mathcal D_{\mathfrak{l}}(\lambda-\alpha_0)\equiv m_\alpha \mathcal D_{\mathfrak{l}_0}(\lambda)\pmod{2}.
\end{aligned}
\end{equation}

Suppose first that $m_\alpha$ is odd. Taking $\lambda=0$ in \eqref{eq:parity-congruence} and using
$\mathcal D_{\mathfrak{l}_0}(0)=1$, we have
    \[
    \frac{I_{\alpha_0}(0)}{2^{\dim\mathfrak{u}_1^--1-s_\alpha^{\mathfrak{l}}}}\equiv1\pmod{2}.
    \]
Consequently,
    \[
        2^{\dim\mathfrak{u}_1^--s_\alpha^{\mathfrak{l}}}
        \nmid I_{\alpha_0}(0).
    \]
    On the other hand, Lemma \ref{lem:optimal-divisor} implies that
$2^{\dim\mathfrak{u}_1^--1-s_\alpha^{\mathfrak{l}}}\mid g_{\alpha_0}\mid 2^{\dim\mathfrak{u}_1^-}$.
In particular, $g_{\alpha_0}$ is a power of $2$. Since $g_{\alpha_0}\mid I_{\alpha_0}(0)$, it follows that
    \[
        g_\alpha=g_{\alpha_0}
        =
        2^{\dim\mathfrak{u}_1^--1-s_\alpha^{\mathfrak{l}}}.
    \]

Conversely, suppose that $m_\alpha$ is even. Since $\mathcal D_{\mathfrak{l}_0}(\lambda)\in\mathbb{Z}$,
 \eqref{eq:parity-congruence} implies that
    \[
        \frac{I_{\alpha_0}(\lambda)}{2^{\dim\mathfrak{u}_1^--1-s_\alpha^{\mathfrak{l}}}}\equiv0\pmod{2}
    \]
for every $\lambda\in P(\Delta_{\mathfrak{l}})$. Hence $2^{\dim\mathfrak{u}_1^--s_\alpha^{\mathfrak{l}}}
\mid I_{\alpha_0}(\lambda)$ for every $\lambda\in P(\Delta_{\mathfrak{l}})$.

By Lemma \ref{lem:optimal-divisor} and the equality $g_{\alpha_0}=g_\alpha$, we obtain
    \begin{equation}\label{eq:improved-divisibility}
        2^{\dim\mathfrak{u}_1^--s_\alpha^{\mathfrak{l}}}
        \mid g_\alpha.
    \end{equation}
Therefore, $g_\alpha\neq2^{\dim\mathfrak{u}_1^--1-s_\alpha^{\mathfrak{l}}}$. This proves the first assertion.

Finally, assume that $\overline{\Delta}_1^+\cap\Delta^i\neq\varnothing$. By the definition of $s_i^*$, for every $\alpha\in\overline{\Delta}_1^+\cap\Delta^i$, we have $s_\alpha^{\mathfrak{l}}\leq s_i^*$.
It follows from Lemma \ref{lem:optimal-divisor} that $2^{\dim\mathfrak{u}_1^--1-s_i^*}\mid2^{\dim\mathfrak{u}_1^--1-s_\alpha^{\mathfrak{l}}}\mid g_\alpha$. Since
    \[
        G_i=
        {\sf gcd}\left(
            \left\{2^{\dim\mathfrak{u}_1^-}\right\}
            \cup
            \left\{
                g_\alpha\mid
                \alpha\in
                \overline{\Delta}_1^+\cap\Delta^i
            \right\}
        \right),
    \]
    we obtain
    \begin{equation}\label{eq:class-lower-divisibility}
        2^{\dim\mathfrak{u}_1^--1-s_i^*}
        \mid G_i.
    \end{equation}

If there exists $\alpha\in\overline{\Delta}_1^+\cap\Delta^i$ such that $s_\alpha^{\mathfrak{l}}=s_i^*$
and $m_\alpha$ is odd, then the first assertion implies that $g_\alpha=2^{\dim\mathfrak{u}_1^--1-s_i^*}$. Since $G_i\mid g_\alpha$, combining this with \eqref{eq:class-lower-divisibility} gives
    \[
    G_i=2^{\dim\mathfrak{u}_1^--1-s_i^*}.
    \]

Conversely, suppose that $m_\alpha$ is even for every $\alpha\in\overline{\Delta}_1^+\cap\Delta^i$
satisfying $s_\alpha^{\mathfrak{l}}=s_i^*$. If $s_\alpha^{\mathfrak{l}}=s_i^*$, then
\eqref{eq:improved-divisibility} gives $2^{\dim\mathfrak{u}_1^--s_i^*}\mid g_\alpha$. If $s_\alpha^{\mathfrak{l}}<s_i^*$, then $s_\alpha^{\mathfrak{l}}\leq s_i^*-1$, and hence Lemma \ref{lem:optimal-divisor} gives
    \[
        2^{\dim\mathfrak{u}_1^--s_i^*}
        \mid
        2^{\dim\mathfrak{u}_1^--1-s_\alpha^{\mathfrak{l}}}
        \mid g_\alpha.
    \]

Consequently, for every $\alpha\in\overline{\Delta}_1^+\cap\Delta^i$, we have $ 2^{\dim\mathfrak{u}_1^--s_i^*}\mid g_\alpha$. By the definition of $G_i$, it follows that $2^{\dim\mathfrak{u}_1^--s_i^*}
\mid G_i$, which implies that
    \[
        G_i\neq
        2^{\dim\mathfrak{u}_1^--1-s_i^*}.
    \]
    This completes the proof.

\end{proof}

\begin{Lem}\label{1-root-case}
Let $\lambda\in P^+(\Delta_\frl)$. Assume $\Psi_\lambda = \{\beta\}$ and that $\mu = \lambda - \beta$ is $\Delta_\frl$-dominant integral. Suppose either
\begin{enumerate}
    \item$\beta$ is isotropic and $\Psi_\mu = \{\beta\}$, or
    \item $\beta$ is non-isotropic, $n_\beta = 1$ and $\Psi_\mu = \varnothing$.
\end{enumerate}
Then $N(\lambda) \simeq L(\mu)$ up to parity reversal. Moreover, $M_\frp(\lambda)^2 = 0$,  and
\[
\mathsf{e}_d(N(\lambda)) = \Theta(\lambda) = \begin{cases}
I_\beta(\lambda) & \text{in (1)}, \\
2^{\dim\fru_1^-} \dim V(\mu) & \text{in (2)}.
\end{cases}
\]
In case (1), $\mathsf{e}_d(L(\lambda)) = I_\beta(\lambda + \beta)$.
\end{Lem}
\begin{proof}
    First we claim that $$\mathcal J_\lambda+\mathcal J_\mu=\text{ch }M_\frp(\mu).$$
\begin{enumerate}
    \item If $\beta$ is isotropic, by \eqref{J-lambda} we have $\mathcal J_\lambda=\chi^\frp_\beta(\mu)$ and $\mathcal J_\mu=\chi^\frp_\beta(\mu-\beta)$. Then $\mathcal J_\lambda+\mathcal J_\mu=\text{ch }M_\frp(\mu)$ by \eqref{chi-nu}.

    \item If $\beta$ is non-isotropic, by \eqref{J-lambda} we have $\mathcal J_\lambda=\chi^\frp(s_\beta\cdot\lambda)=\chi^\frp(\mu)=\text{ch }M_\frp(\mu)$ and $\mathcal J_\mu=0$.
\end{enumerate}
Since \(\mu\) is Levi-dominant integral, \(w \cdot \mu \le \mu\) with equality only for \(w = 1\); moreover \(w\beta\) is positive in the isotropic case. Hence \eqref{ch-M} and \eqref{chi-nu} show that \(\mathrm{Supp}(\mathcal{J}_\lambda) \subseteq \mu - \mathbb{Z}_{\ge 0}\Pi\) with \((\mathcal{J}_\lambda)_\mu = 1\). By Lemma \ref{3}, all summands of the Jantzen sum are genuine characters of submodules of \(N(\lambda)\). Therefore \(N(\lambda)_\mu\) is one-dimensional, and there are no weights of \(N(\lambda)\) strictly above \(\mu\). Choose a nonzero \(v_\mu \in N(\lambda)_\mu\); it is a highest weight vector of \(N(\lambda)\). Thus $\mathcal U(\mathfrak g)v_\mu\subseteq N(\lambda)$ is a highest weight module with highest weight $\mu$. Then we have 
\[
\operatorname{ch}L(\mu)\preceq\operatorname{ch}\big(\mathcal U(\mathfrak g)v_\mu\big)\preceq
\operatorname{ch}N(\lambda), \qquad \operatorname{ch}N(\lambda)\preceq \mathcal J_\lambda,
\qquad
\operatorname{ch}N(\mu)\preceq \mathcal J_\mu
\]
by Lemma \ref{3}. Hence
\[
\begin{aligned}
\operatorname{ch}L(\mu)&\preceq\operatorname{ch}N(\lambda)\\&\preceq \mathcal J_\lambda\\&=\operatorname{ch}M_{\mathfrak p}(\mu)-\mathcal J_\mu\\&\preceq\operatorname{ch}M_{\mathfrak p}(\mu)
-\operatorname{ch}N(\mu)\\&=\operatorname{ch}L(\mu).
\end{aligned}
\]
In particular, \(\mathrm{ch}\, N(\lambda) = \mathrm{ch}\, L(\mu) = \mathcal{J}_\lambda\), and the  submodule \(\mathcal{U}(\mathfrak{g})v_\mu\) has the same character. It therefore equals \(N(\lambda)\), and its surjection onto the simple highest weight module of weight \(\mu\) has zero kernel. Hence \(N(\lambda) \simeq L(\mu)\) with the parity convention of the statement.  Lemma \ref{3} gives $M_\frp(\lambda)^2 = 0$.

Lemma \ref{lem-theta=e} gives $\mathsf{e}_d(N(\lambda)) = \Theta(\lambda)$ when $M_\frp(\lambda)^2 = 0$.
\begin{enumerate}
    \item If $\beta$ is isotropic, by \eqref{constant} we have $\Theta(\lambda)=I_\beta(\lambda)$.
    \item If $\beta$ is non-isotropic, by \eqref{constant} we have $\Theta(\lambda)=2^{\dim\fru_1^-}\mathcal D_\frl(\mu)=2^{\dim\fru_1^-}\dim V(\mu)$.
\end{enumerate}
For the last assertion, by Lemma \ref{exact-sequence} we have $\mathsf{e}_d(M_{\mathfrak p}(\lambda))
=\mathsf{e}_d(N(\lambda))+\mathsf{e}_d(L(\lambda))$, which means that 
\begin{align*}
    \mathsf{e}_d(L(\lambda))&=\mathsf{e}_d(M_{\mathfrak p}(\lambda))-\mathsf{e}_d(N(\lambda))\\&=2^{\dim\fru_1^-} \dim V(\lambda)-\mathsf{e}_d(N(\lambda))\qquad\text{by Proposition }\ref{GK-e-M}\\&=2^{\dim\fru_1^-} \dim V(\lambda)-I_\beta(\lambda)\\&=I_\beta(\lambda + \beta)\qquad\text{ by }\eqref{I+I}.
\end{align*}

\end{proof}

\begin{proof}[Proof of Theorem~\ref{thm-divilibity}]
Fix $1\leq i\leq n$. By definition, $G_i\mid 2^{\dim\mathfrak u_1^-}$. For $\lambda\in P^+(\Delta_{\mathfrak l})$, Proposition~\ref{coff} and Lemma \ref{lem:optimal-divisor}(1) give
$\mathcal D_{\mathfrak l}(s_\alpha\cdot\lambda)\in\mathbb Z$ for $\alpha\in\Psi_{\lambda,\mathrm{non\text{-}iso}}^i$ and $G_i\mid g_\alpha\mid I_\alpha(\lambda)$
for $\alpha\in\Psi_{\lambda,\mathrm{iso}}^i$.

It follows from \eqref{constant} that $G_i\mid\Theta_i(\lambda)$. For $\lambda\in\mathcal S_i$, we have $\Psi_\lambda=\Psi_\lambda^i$ and $M_{\mathfrak p}(\lambda)^2=0$. Hence \eqref{constant} and
Lemma \ref{lem-theta=e} give
\[
\begin{aligned}
\Theta_i(\lambda)&=\Theta(\lambda)=\mathsf e_d(N(\lambda)),\\
\mathsf e_d(L(\lambda))
 &=2^{\dim\mathfrak u_1^-}\dim V(\lambda)-\Theta_i(\lambda).
\end{aligned}
\]
Thus $G_i$ divides both $\mathsf e_d(N(\lambda))$ and $\mathsf e_d(L(\lambda))$ for every $\lambda\in\mathcal S_i$.

We now construct the elements in $\mathcal S_i$. Consider the roots in $(\Delta^i\cap\Delta_{\mathfrak u})\setminus 2\Delta_1^+$, the only roots that can occur in $\Psi_\lambda^i$. This set contains $\alpha_i$ if $\alpha_i\notin 2\Delta_1^+$ and $\alpha_i/2$ otherwise. By Section \ref{subsection-determinant formula}, for each such $\alpha$ there is a unique $\widehat\alpha\in\mathbb Q_{>0}\alpha$ such that $\widehat\alpha-\alpha_i\in\mathbb Q\Delta_{\mathfrak l}$. In the root systems \eqref{classical-type}, two distinct proportional positive roots must be an odd root and its double. For non-isotropic roots this follows by doubling the odd roots and using the reducedness of $\Delta_0$. For isotropic roots it follows from the end of the proof of \cite[Lemma 13]{OY18}. Consequently, for distinct roots $\alpha,\gamma$ under consideration,
\[
 0\ne\widehat\alpha-\widehat\gamma\in\mathbb Q\Delta_{\mathfrak l}.
\]

All non-isotropic roots under consideration, if any, lie in the real span $F$ of a single irreducible component of $\Delta_0$. Indeed, each such root or its double is even. Since $\mathrm I\subseteq\Delta_0$, the decomposition of $\mathbb Q\Delta_0$ into the rational spans of its irreducible
components induces a direct sum decomposition of $\mathbb Q\Delta_0/\mathbb Q\Delta_{\mathfrak l}$.
The images of the non-isotropic roots under consideration are nonzero and proportional, so they lie in the same summand. We may rescale the invariant form to make its restriction to $F$ positive definite. This preserves all coroot pairings and isotropy conditions.

Suppose that $\overline{\Delta}_1^+\cap\Delta^i\ne\varnothing$. By Lemma \ref{lem:optimal-divisor}(2), each $g_\alpha$ is a positive divisor of $2^{\dim\mathfrak u_1^-}$. Since powers of $2$ are totally
ordered by divisibility, we may choose $\beta\in\overline{\Delta}_1^+\cap\Delta^i$ such that
\[
 g_\beta=\min_{\alpha\in\overline{\Delta}_1^+\cap\Delta^i}g_\alpha=G_i.
\]
If non-isotropic roots also occur, fix one such root $\alpha$. Since $\beta\in\mathbb Q_{>0}\alpha+\mathbb Q\Delta_{\mathfrak l}$, the sum $b$ of the components of $\beta$ outside $F$ belongs to $\mathbb Q\Delta_{\mathfrak l}$. Thus $b\perp F$ and $0\ne\beta-b\in F$, since $\beta\notin\mathbb Q\Delta_{\mathfrak l}$. As $(\beta,\beta)=0$, we obtain
\[
 (-b,\beta)=(\beta-b,\beta-b)>0,\qquad(-b,\widehat\alpha)=0
\]
for every non-isotropic root $\alpha$ under consideration. In particular, $(-b,\widehat\alpha-\widehat\beta)<0$ for all such $\alpha$.

Choose a $\Delta_{\mathfrak l}$-regular $\eta\in\mathbb Q\Delta_{\mathfrak l}$ such that the values $(\eta,\widehat\alpha)$ are pairwise distinct. When both kinds of roots occur, choose $\eta$ sufficiently close to $-b$ to ensure that $\operatorname{Re}(\eta,\widehat\alpha-\widehat\beta)<0$
for every non-isotropic root $\alpha$ under consideration. Such a choice is possible because the form on
$\mathbb C\Delta_{\mathfrak l}$ is nondegenerate and each nonzero difference \(\widehat{\alpha} - \widehat{\gamma}\) belongs to \(\mathbb{Q}\Delta_{\mathfrak{l}}\). The excluded equalities therefore define finitely many proper real linear subspaces of $\mathbb R\Delta_{\mathfrak l}$, and $\mathbb Q\Delta_{\mathfrak l}$ is dense in $\mathbb R\Delta_{\mathfrak l}$.

If $\overline{\Delta}_1^+\cap\Delta^i=\varnothing$, the values $(\eta,\widehat\alpha)$ are real by orthogonality of the even components and positive definiteness on $F$. Choose $\beta$ at
their unique maximum. Thus, in all cases, for every $\alpha\ne\beta$ under consideration,
\[
\begin{aligned}
 (\eta,\widehat\alpha-\widehat\beta)&\ne0
 &&\text{if $\alpha$ is isotropic},\\
 \operatorname{Re}(\eta,\widehat\alpha-\widehat\beta)&<0
 &&\text{if $\alpha$ is non-isotropic}.
\end{aligned}
\]
The group $W_{\mathfrak l}$ permutes the roots under consideration and acts trivially modulo $\mathbb Q\Delta_{\mathfrak l}$ on the root lattice. Hence $\widehat{w\alpha}=w\widehat\alpha$ for
$w\in W_{\mathfrak l}$. Choose $w\in W_{\mathfrak l}$ taking $\eta$ into the dominant chamber.
Replacing $\eta$ and $\beta$ by $w\eta$ and $w\beta$, respectively, and multiplying $w\eta$ by a positive integer, we may assume that
\[
 (\eta,\gamma^\vee)\in\mathbb Z_{>0}\qquad(\gamma\in\mathrm I).
\]
This preserves the preceding conditions and, by Lemma \ref{lem:optimal-divisor}(3), the equality $g_\beta=G_i$ when $\beta$ is isotropic. If $\mathrm I=\varnothing$, there is only one root under consideration and we take $\eta=0$.

Fix $\nu\in P(\Delta_{\mathfrak l})$ and recall the choice of $\xi\in E$ in Section \ref{subsection-Jantzen filtration}. Since $(\xi,\beta)\ne0$ and $\ker p_i=\ker\ell_\beta$, the solutions of
\[
 \lambda_t\in\nu+t\eta+E,\qquad(\lambda_t+\rho,\beta)=\tfrac12(\beta,\beta)
\]
form the affine space
\[
 \nu+t\eta+\frac{\tfrac12(\beta,\beta)-(\nu+t\eta+\rho,\beta)}{(\xi,\beta)}\,\xi+\ker p_i .
\]
For $\alpha\in\Delta_{\mathfrak u}\setminus\Delta^i$, the restriction of $\ell_\alpha$ to $\ker p_i$ is nonzero. Thus, for $\varepsilon=0,1$ and $t\in\mathbb Z_{\ge0}$, the conditions
$\alpha\in\Psi_{\lambda_t-\varepsilon\beta}$ exclude at most countably many proper affine hyperplanes in $\ker p_i$. As in the proof of Theorem \ref{theta-reducibility}, we may choose a single element of $\ker p_i$ outside their union over $\mathbb C$ so that for all $t$
\[
 \Psi_{\lambda_t}=\Psi_{\lambda_t}^i,\qquad\Psi_{\lambda_t-\beta}=\Psi_{\lambda_t-\beta}^i.
\]
If $\ker p_i=0$, there are no other classes to exclude. For $\gamma\in\mathrm I$ and $\varepsilon=0,1$, we have
\[
 (\lambda_t-\varepsilon\beta,\gamma^\vee)=(\nu-\varepsilon\beta,\gamma^\vee)+t(\eta,\gamma^\vee).
\]
The first term on the right is integral and the coefficient of $t$ is a positive integer. Hence $\lambda_t,\lambda_t-\beta\in P^+(\Delta_{\mathfrak l})$ for $t\gg0$.

For every $\alpha\ne\beta$ under consideration and $\varepsilon=0,1$, the orthogonality of $E$ to $\widehat\alpha-\widehat\beta$ gives
\[
\begin{aligned}
 (\lambda_t-\varepsilon\beta+\rho,\widehat\alpha)
 &=(\nu+\rho,\widehat\alpha-\widehat\beta)
   +\tfrac12(\beta,\widehat\beta)-\varepsilon(\beta,\widehat\alpha)\\
 &\quad+t(\eta,\widehat\alpha-\widehat\beta).
\end{aligned}
\]
For $t\gg0$, this expression is nonzero if $\alpha$ is isotropic and has negative real part if $\alpha$ is non-isotropic. In the latter case, $(\alpha,\widehat\alpha)>0$ since $\widehat\alpha\in\mathbb Q_{>0}\alpha$ and $\alpha\in F$. Thus
\[
 \operatorname{Re}(\lambda_t-\varepsilon\beta+\rho,\alpha^\vee)
 =\frac{2\operatorname{Re}(\lambda_t-\varepsilon\beta+\rho,\widehat\alpha)}
        {(\alpha,\widehat\alpha)}<0.
\]
In either case $\alpha\notin\Psi_{\lambda_t-\varepsilon\beta}$.
Since $(\lambda_t-\varepsilon\beta+\rho,\beta)=\bigl(\tfrac12-\varepsilon\bigr)(\beta,\beta)$,
we obtain
\[
 \Psi_{\lambda_t}=\{\beta\},\qquad
 \Psi_{\lambda_t-\beta}=
 \begin{cases}
 \{\beta\},&\text{if $\beta$ is isotropic},\\
 \varnothing,&\text{if $\beta$ is non-isotropic}.
 \end{cases}
\]
In the non-isotropic case, $n_\beta$ equals $1$ at $\lambda_t$ and $-1$ at $\lambda_t-\beta$. Lemma \ref{1-root-case} now gives $\lambda_t\in\mathcal S_i$ for all sufficiently large integers $t$.
In particular, $\mathcal S_i\ne\varnothing$.

It remains to prove the reverse divisibilities. For any polynomial $f$ of degree at most $|\Delta_{\mathfrak l}^+|$, the forward difference of order $|\Delta_{\mathfrak l}^+|+1$
with step $T$ vanishes. Hence
\begin{equation}\label{eq:polynomial-divisibility}
 f(0)=\sum_{j=1}^{|\Delta_{\mathfrak l}^+|+1}
 (-1)^{j-1}\binom{|\Delta_{\mathfrak l}^+|+1}{j}f(jT)
 \qquad(T\in\mathbb Z_{>0}).
\end{equation}
Taking $T$ sufficiently large shows that any common divisor of the integer values $f(t)$ for all sufficiently large $t$ divides $f(0)$. Recall that $\mathcal D_{\mathfrak l}$ and, for isotropic $\beta$, $I_\beta$ depend only on the Levi labels and have degree at most
$|\Delta_{\mathfrak l}^+|$. In particular, they are invariant under translation by $E$.

If $\overline{\Delta}_1^+\cap\Delta^i=\varnothing$, take $\nu=\beta$. By Lemma \ref{1-root-case}, for $t\gg0$ we have
\[
 \mathsf e_d(N(\lambda_t))
 =2^{\dim\mathfrak u_1^-}\mathcal D_{\mathfrak l}(\lambda_t-\beta)
 =2^{\dim\mathfrak u_1^-}\mathcal D_{\mathfrak l}(t\eta).
\]
Applying \eqref{eq:polynomial-divisibility} to the polynomial on the right gives
\[
\mathop{\sf gcd}\limits_{\lambda\in\mathcal S_i}\mathsf e_d(N(\lambda))\mid 2^{\dim\mathfrak u_1^-}\mathcal D_{\mathfrak l}(0)=2^{\dim\mathfrak u_1^-}=G_i.
\]

If $\overline{\Delta}_1^+\cap\Delta^i\ne\varnothing$,
Lemma \ref{1-root-case} gives, for $t\gg0$,
\[
\begin{aligned}
 \mathsf e_d(N(\lambda_t))&=I_\beta(\nu+t\eta),\\
 \mathsf e_d(L(\lambda_t))&=I_\beta(\nu+t\eta+\beta).
\end{aligned}
\]
For each $\nu\in P(\Delta_{\mathfrak l})$, applying
\eqref{eq:polynomial-divisibility} to these two polynomials yields
\[
\begin{aligned}
 \mathop{\sf gcd}\limits_{\lambda\in\mathcal S_i}
 \mathsf e_d(N(\lambda))&\mid I_\beta(\nu),\\
 \mathop{\sf gcd}\limits_{\lambda\in\mathcal S_i}
 \mathsf e_d(L(\lambda))&\mid I_\beta(\nu+\beta).
\end{aligned}
\]
Since $P(\Delta_{\mathfrak l})+\beta=P(\Delta_{\mathfrak l})$, Lemma \ref{lem:optimal-divisor}(1) implies that both greatest common divisors divide $g_\beta=G_i$. The divisibility established at the
beginning of the proof therefore gives
\[
 \mathop{\sf gcd}\limits_{\lambda\in\mathcal S_i}\mathsf e_d(L(\lambda))=G_i.
\]

Finally, since $\mathcal S_i\subseteq P^+(\Delta_{\mathfrak l})$ and $\Theta_i(\lambda)=\Theta(\lambda)=\mathsf e_d(N(\lambda))$ for $\lambda\in\mathcal S_i$, in both cases we have
\[
\begin{aligned}
 G_i\mid \mathop{\sf gcd}\limits_{\lambda\in P^+(\Delta_{\mathfrak l})} \Theta_i(\lambda)\mid \bigg(\mathop{\sf gcd}\limits_{\lambda\in\mathcal S_i}\Theta(\lambda)
 =\mathop{\sf gcd}\limits_{\lambda\in\mathcal S_i}\mathsf e_d(N(\lambda))\bigg)\mid G_i .
\end{aligned}
\]
For \(n > 0\), \(G\) divides every \(\Theta(\lambda)\) because \(G \mid G_i\) for every \(i\). Conversely, any common divisor of all \(\Theta(\lambda)\) divides the gcd over each \(\mathcal{S}_i\), namely \(G_i\), and hence divides \(G\).
\end{proof}

\begin{Cor}\label{cor-irreducibility}
Let $\lambda\in P^+(\Delta_{\mathfrak{l}})$. Then the following conditions are equivalent.
\begin{enumerate}
\item $M_{\mathfrak{p}}(\lambda)$ is irreducible.

\item $\Theta_i(\lambda)<G_i$ for every $1\leq i\leq n$.

\item $\Theta(\lambda)<G$.

\item $\Psi_{\lambda,\mathrm{iso}}=\varnothing$ and $\Theta(\lambda)<2^{\dim\fru_1^-}$.

\item $\Psi_{\lambda,\mathrm{iso}}=\varnothing$ and
        \[
            \sum_{\alpha\in
            \Psi_{\lambda,\mathrm{non\text{-}iso}}}
            \prod_{\substack{
                \gamma\in\Delta_{\mathfrak{l}}^+\\
                (\alpha,\gamma^\vee)\neq0
            }}
            \left(
                1-\frac{n_\alpha(\alpha,\gamma^\vee)}
                {(\lambda+\rho,\gamma^\vee)}
            \right)=0.
        \]
    \end{enumerate}
\end{Cor}

\begin{proof}
    By Theorems \ref{theta-reducibility} and \ref{thm-divilibity}, we have
    \[
    \Theta_i(\lambda)\in\mathbb{Z}_{\geq0},\qquad G_i\mid\Theta_i(\lambda)
    \]
    for every $1\leq i\leq n$. Hence
    \[
        \Theta_i(\lambda)=0\iff\Theta_i(\lambda)<G_i.
    \]
    Since $\Theta(\lambda)=\sum_{i=1}^n\Theta_i(\lambda)$, it follows that
    \[
        \Theta(\lambda)=0\iff\Theta_i(\lambda)<G_i\quad\text{for every }1\leq i\leq n.
    \]
    Moreover, by the definition of $G$, we have $G\mid G_i$ for every $i$, which implies that
    $G\mid\Theta(\lambda)$. Consequently,
    \[
        \Theta(\lambda)=0\iff\Theta(\lambda)<G.
    \]
    Together with Theorem \ref{theta-reducibility}, this proves the equivalence of (1), (2) and (3).

    By \cite[Lemma 13]{OY18}, if $M_{\mathfrak{p}}(\lambda)$ is irreducible, then $ \Psi_{\lambda,\mathrm{iso}}=\varnothing$. Furthermore, if
    $\Psi_{\lambda,\mathrm{iso}}=\varnothing$,
    then \eqref{constant} gives
    \[
\Theta(\lambda)=2^{\dim\fru_1^-}\sum_{\alpha\in\Psi_{\lambda,\mathrm{non\text{-}iso}}}\mathcal{D}_{\mathfrak{l}}(s_\alpha\cdot\lambda).
    \]
    Since $\mathcal{D}_{\mathfrak{l}} (s_\alpha\cdot\lambda)\in\mathbb{Z}$ by Proposition \ref{coff}, we obtain $ 2^{\dim\fru_1^-}\mid\Theta(\lambda)$. Thus, under the assumption that
    $\Psi_{\lambda,\mathrm{iso}}=\varnothing$, we have
    \[
    \Theta(\lambda)=0\iff\Theta(\lambda)<2^{\dim\fru_1^-}.
    \]
    This proves the equivalence of (1) and (4).

    It remains to prove the equivalence of (4) and (5). By the definition of $\mathcal{D}_{\mathfrak{l}}$, we have
    \begin{align*}
    \mathcal{D}_{\mathfrak{l}}(s_\alpha\cdot\lambda)&=\prod_{\gamma\in\Delta_{\mathfrak{l}}^+}
    \frac{(s_\alpha\cdot\lambda+\rho,\gamma^\vee)}{(\rho_{\mathfrak{l}},\gamma^\vee)}\\&=
    \prod_{\gamma\in\Delta_{\mathfrak{l}}^+}\frac{(\lambda+\rho-n_\alpha\alpha,\gamma^\vee)}
    {(\rho_{\mathfrak{l}},\gamma^\vee)}\\&=\mathcal{D}_{\mathfrak{l}}(\lambda)
    \prod_{\gamma\in\Delta_{\mathfrak{l}}^+}\left(1-\frac{n_\alpha(\alpha,\gamma^\vee)}
    {(\lambda+\rho,\gamma^\vee)}\right)\\&=\mathcal{D}_{\mathfrak{l}}(\lambda)\prod_{\substack{
    \gamma\in\Delta_{\mathfrak{l}}^+\\(\alpha,\gamma^\vee)\neq0 }}\left(1-\frac{n_\alpha(\alpha,\gamma^\vee)}{(\lambda+\rho,\gamma^\vee)}\right).
    \end{align*}
    If $\Psi_{\lambda,\mathrm{iso}}=\varnothing$, it follows that
    \begin{align*}
    \Theta(\lambda)&=2^{\dim\fru_1^-}\mathcal{D}_{\mathfrak{l}}(\lambda)\sum_{\alpha\in
    \Psi_{\lambda,\mathrm{non\text{-}iso}}}\prod_{\substack{\gamma\in\Delta_{\mathfrak{l}}^+\\
    (\alpha,\gamma^\vee)\neq0}}\left(1-\frac{n_\alpha(\alpha,\gamma^\vee)}{(\lambda+\rho,\gamma^\vee)}
    \right).
    \end{align*}
    Since $\lambda\in P^+(\Delta_{\mathfrak{l}})$, we have
    \[
        \mathcal{D}_{\mathfrak{l}}(\lambda)
        =\dim V(\lambda)>0.
    \]
    Therefore, when $\Psi_{\lambda,\mathrm{iso}}=\varnothing$, $\Theta(\lambda)=0$ if and only if
    \[
        \sum_{\alpha\in
        \Psi_{\lambda,\mathrm{non\text{-}iso}}}
        \prod_{\substack{
            \gamma\in\Delta_{\mathfrak{l}}^+\\
            (\alpha,\gamma^\vee)\neq0
        }}
        \left(
            1-\frac{n_\alpha(\alpha,\gamma^\vee)}
            {(\lambda+\rho,\gamma^\vee)}
        \right)=0.
    \]
    This completes the proof.
\end{proof}

\begin{Exam}
Let $\mathfrak g=\mathfrak{sl}(3|1)$ with the standard simple root system
\[
\Pi=\{\epsilon_1-\epsilon_2,\epsilon_2-\epsilon_3,\epsilon_3-\delta\}.
\]
Take ${\rm I}=\{\gamma=\epsilon_1-\epsilon_2\}$. Then
\[
\Delta_{\mathfrak l}^+=\{\gamma\},\qquad\dim\mathfrak u_0^-=2,\qquad\dim\mathfrak u_1^-=3.
\]
Moreover, we have
\[
\begin{aligned}
\Delta^1\cap\Delta_{\mathfrak u}&=\{\epsilon_1-\epsilon_3,\epsilon_2-\epsilon_3\},\\
\Delta^2\cap\Delta_{\mathfrak u}&=\{\epsilon_1-\delta,\epsilon_2-\delta\},\\
\Delta^3\cap\Delta_{\mathfrak u}&=\{\epsilon_3-\delta\}.
\end{aligned}
\]
For $\nu\in P^+(\Delta_{\mathfrak l})$, put $m=(\nu,\gamma^\vee)$. By the Weyl dimension formula,
\[
\mathcal D_{\mathfrak l}(\nu)=(\nu+\rho,\gamma^\vee)=m+1.
\]
Since $\Delta_1^+=\{\epsilon_i-\delta\mid 1\leq i\leq3\}$, the definition of $I_\alpha(\nu)$ gives
\[
I_\alpha(\nu)=4(m+1)-2(\alpha,\gamma^\vee)\qquad(\alpha\in\Delta_1^+).
\]
In particular,
\[
\begin{aligned}
I_{\epsilon_1-\delta}(\nu)&=4m+2,\\I_{\epsilon_2-\delta}(\nu)&=4m+6,\\I_{\epsilon_3-\delta}(\nu)&=4m+4.
\end{aligned}
\]
It follows that
\[
g_{\epsilon_1-\delta}=g_{\epsilon_2-\delta}=2,\qquad g_{\epsilon_3-\delta}=4.
\]
Consequently,
\[
G_1=8,\qquad G_2=2,\qquad G_3=4,\qquad G=\mathop{\sf gcd}\{8,2,4\}=2.
\]

Take $\lambda,\lambda'\in P^+(\Delta_{\mathfrak l})$ such that
\[
\lambda+\rho=\epsilon_1+\frac12\delta,\qquad\lambda'+\rho=\epsilon_1+2\epsilon_3-\delta.
\]

For $\lambda$, we have
\[
\Psi_{\lambda,\mathrm{non\text{-}iso}}=\{\alpha=\epsilon_1-\epsilon_3\},\qquad\Psi_{\lambda,\mathrm{iso}}=\varnothing.
\]
Since $n_\alpha=1$ and $(\alpha,\gamma^\vee)=1$, we obtain
\[
\begin{aligned}
\mathcal D_{\mathfrak l}(s_\alpha\cdot\lambda)&=(\lambda+\rho-n_\alpha\alpha,\gamma^\vee)\\
&=1-1=0.
\end{aligned}
\]
Thus
\[
\Theta_1(\lambda)=\Theta_2(\lambda)=\Theta_3(\lambda)=\Theta(\lambda)=0.
\]
In particular, $\Theta(\lambda)<G$. Equivalently,
\[
\sum_{\alpha\in\Psi_{\lambda,\mathrm{non\text{-}iso}}}\prod_{\substack{\gamma\in\Delta_{\mathfrak l}^+\\
(\alpha,\gamma^\vee)\neq0}}\left(1-\frac{n_\alpha(\alpha,\gamma^\vee)}{(\lambda+\rho,\gamma^\vee)}
\right)=1-\frac{1}{1}=0.
\]
Hence $M_{\mathfrak p}(\lambda)$ is irreducible by Corollary \ref{cor-irreducibility}.

On the other hand, for $\lambda'$, we have
\[
\Psi_{\lambda',\mathrm{non\text{-}iso}}=\varnothing,\qquad\Psi_{\lambda',\mathrm{iso}}=\{\epsilon_1-\delta\}.
\]
Since $(\lambda',\gamma^\vee)=0$, it follows that
\[
\Theta_1(\lambda')=\Theta_3(\lambda')=0,\qquad\Theta_2(\lambda')=I_{\epsilon_1-\delta}(\lambda')=2.
\]
Consequently, $\Theta(\lambda')=2=G$ and hence $M_{\mathfrak p}(\lambda')$ is reducible.

This example shows that the strict inequality  $\Theta(\lambda)<G$ in Corollary \ref{cor-irreducibility} cannot be  replaced by $\Theta(\lambda)\leq G$. Moreover,  although $\Theta(\lambda')=2<2^{\dim\mathfrak u_1^-}=8$, the module $M_{\mathfrak p}(\lambda')$ is reducible. Thus the condition $\Psi_{\lambda,\mathrm{iso}}=\varnothing$ in Corollary \ref{cor-irreducibility}(4) cannot be omitted.
\end{Exam}

\section{Applications to Lie algebras}\label{section-application}
In this section $\mathfrak{g}$ is a complex semisimple Lie algebra and $\mathfrak{p}$ is a fixed standard parabolic subalgebra. By definition, the \textit{socle} of a module is its maximal semisimple submodule. A weight $\lambda$ is \textit{socular} for $\mathfrak{p}$ if $L(\lambda)$ occurs in the socle of a generalized Verma module for this same $\mathfrak{p}$.

\begin{Lem}{\cite{Ir85}}
    Let $L(\lambda)$ be the simple quotient of $M_\frp(\lambda)$. Then $\lambda$ is a socular weight if and only if $\mathrm{GKdim}L(\lambda) = \dim \mathfrak{u}$.
\end{Lem}

\begin{Thm}\label{main-Thm-Lie-algebra}
    Let $M_{\mathfrak{p}}(\lambda)$ be a parabolic Verma module. Then the following are equivalent.
\begin{enumerate}
    \item $M_{\mathfrak{p}}(\lambda)$ is irreducible.

    \item $(\GKD L(\lambda),{\sf e}(L(\lambda)))=(\dim\fru,\dim_{\C}V(\lambda))$.
\end{enumerate}
\end{Thm}
\begin{proof}
    $(1)\Rightarrow(2)$ If  $M_{\mathfrak{p}}(\lambda)$ is irreducible, then $M_{\mathfrak{p}}(\lambda)=L(\lambda)$. Hence 
    \begin{align*}
        \GKD L(\lambda)&=\GKD M_{\mathfrak{p}}(\lambda)=\dim\fru,\\{\sf e}(L(\lambda))&={\sf e}(M_{\mathfrak{p}}(\lambda))={\sf e}(V(\lambda))=\dim_{\C}V(\lambda).
    \end{align*}

$(2)\Rightarrow(1)$ If $(\GKD L(\lambda),{\sf e}(L(\lambda)))=(\dim\fru,\dim_{\C}V(\lambda))$, set $d=\dim\fru$. Then ${\sf e}_d(M_{\mathfrak{p}}(\lambda))=\dim_{\C}V(\lambda)$. Since the module has finite length, we take a simple submodule of $M_{\mathfrak{p}}(\lambda)$, denoted by $L(\mu)$. Then $\mu$ is a socular weight. So $\GKD L(\mu)=d$ and ${\sf e}_d(L(\mu))\geq1$.
If $\mu=\lambda$, then $M_{\mathfrak{p}}(\lambda)=L(\mu)=L(\lambda)$ is irreducible.

Now assume that $\mu\neq\lambda$ and set $N=M_{\mathfrak p}(\lambda)/L(\mu)$. Then we have a short exact sequence
\[
    0\longrightarrow L(\mu)\longrightarrow M_{\mathfrak p}(\lambda)\longrightarrow N\longrightarrow 0.
\]
By Lemma \ref{exact-sequence}, we obtain
\begin{align*}
    \dim_{\mathbb C}V(\lambda)={\sf e}_d(M_{\mathfrak p}(\lambda))={\sf e}_d(L(\mu))+{\sf e}_d(N)\geq 1+{\sf e}_d(N).
\end{align*}
Consequently,
\begin{align}\label{e-N}
     {\sf e}_d(N)\leq \dim_{\mathbb C}V(\lambda)-1.
\end{align}
   
On the other hand, since $\mu\neq\lambda$, we have $L(\mu)\subseteq N(\lambda)$, where $N(\lambda)$ is the unique maximal proper submodule of $M_{\mathfrak p}(\lambda)$. Hence there exists a short exact sequence
\[
    0\longrightarrow N(\lambda)/L(\mu)\longrightarrow N\longrightarrow L(\lambda) \longrightarrow 0.
\]
By Lemma \ref{exact-sequence}, we obtain
\begin{align*}
    {\sf e}_d(N)={\sf e}_d(N(\lambda)/L(\mu))+{\sf e}_d(L(\lambda))\geq {\sf e}_d(L(\lambda))={\sf e}(L(\lambda))=\dim_{\mathbb C}V(\lambda).
\end{align*}
Combining this with \eqref{e-N} gives
\[
    \dim_{\mathbb C}V(\lambda)\leq {\sf e}_d(N)\leq \dim_{\mathbb C}V(\lambda)-1,
\]
a contradiction. Thus $\mu=\lambda$.

\end{proof}

\begin{Exam}
Let $\mathfrak g=\mathfrak{sl}_3$ and let $\mathfrak p$ be the standard parabolic with Levi simple root $\alpha_1$. Write $\omega_1,\omega_2$ for the fundamental weights. Take $\lambda=\omega_1-2\omega_2$. Then $\dim\mathfrak u=2$ and $\dim V(\lambda)=2$ and  $\Psi_\lambda=\{\beta=\alpha_1+\alpha_2\}$, with $n_\beta=1$. For $\mu=\lambda-\beta$, one has $\dim V(\mu)=1$ and $\Psi_\mu=\varnothing$. Thus $\operatorname{ch}N(\lambda)=\operatorname{ch}M_{\frp}(\mu)$,
and $N(\lambda)\simeq M_{\frp}(\mu)$ is simple by Lemma \ref{1-root-case}. Consequently,
\[
({\sf d}(M_{\frp}(\lambda)),{\sf e}(M_{\frp}(\lambda)))
=(2,2),\qquad
({\sf d}(L(\lambda)),{\sf e}(L(\lambda)))=(2,1).
\]
Hence equality of GK dimensions alone does not imply
irreducibility for non-scalar generalized Verma modules.
\end{Exam}

\begin{Cor}{\cite[Theorem 1.1]{BX19}}
    If $\dim_{\mathbb{C}} V(\lambda) = 1$, then $M_{\mathfrak{p}}(\lambda)$ is irreducible if and only if $\mathrm{GKdim}\, L(\lambda) = \dim \mathfrak{u}$. In this case ${\sf e}(L(\lambda)) = 1$.
\end{Cor}
\begin{proof}
    If $\mathrm{GKdim}\, L(\lambda) = \dim \mathfrak{u} = d$, then $0 < \mathsf{e}_d(L(\lambda)) \leq \mathsf{e}_d(M_{\mathfrak{p}}(\lambda)) = 1$. Hence ${\sf e}(L(\lambda)) = 1$. Theorem \ref{main-Thm-Lie-algebra} now gives the equivalence.
\end{proof}

\section*{Generative AI Usage}
ChatGPT was used in revising some selected proofs and minor mathematical or typographical details. The mathematical ideas, conceptual framework, and proof strategies were developed by the author, who verified the AI-assisted content and take full responsibility for the manuscript.

\bibliographystyle{alpha}
\bibliography{reference.bib}

\end{document}